\documentclass{amsart}%[12pt,reqno]
\usepackage{amsmath,amsthm,amssymb,amsfonts,amscd}
\usepackage{mathrsfs}
\usepackage{bbding}
\usepackage{graphicx,latexsym}
\usepackage{hyperref}
\usepackage{geometry}
\usepackage{color}
\usepackage{xcolor}
\usepackage[english]{babel}
\usepackage{mathtools}
\hypersetup{
    colorlinks,
    linkcolor={red!50!black},
    citecolor={blue!50!black},
    urlcolor={blue!80!black}
}

\numberwithin{equation}{section}

\theoremstyle{plain}
\newtheorem{theorem}[equation]{Theorem}
\newtheorem*{theorem*}{Theorem}
\newtheorem{lemma}[equation]{Lemma}
\newtheorem{corollary}[equation]{Corollary}
\newtheorem{proposition}[equation]{Proposition}

\theoremstyle{definition}

\theoremstyle{remark}

\renewcommand{\Re}{\operatorname{Re}}
\renewcommand{\Im}{\operatorname{Im}}

\newcommand{\Sym}{\operatorname{Sym}}
\newcommand{\Ad}{\operatorname{Ad}}

\renewcommand{\mod}{\operatorname{mod}\,}

\renewcommand{\a}{\alpha}

\renewcommand{\d}{\delta}
\newcommand{\D}{\Delta}

\renewcommand{\Im}{\operatorname{Im}}

\begin{document}

\title[Mixed moment of $L$-functions in the level aspect]{Mixed moment of symmetric square and adjoint square $L$-functions in the level aspect}
\author{Zhiwei Liu}
\address{Data Science Institute \\ Shandong University \\ Jinan \\Shandong 250100 \\China}
\email{zwliu@mail.sdu.edu.cn}

\begin{abstract}
In this paper, we establish an asymptotic formula for the mixed moment of $L(1/2,\Sym^2f)$ and $L(1/2,\Ad^2f)$ for cusp forms $f$ of fixed weight, prime level $q$ and quadratic nebentypus $\chi$ in the level aspect with a power-saving error term. As an application, we obtain an effective simultaneous non-vanishing result for these two central values. We also deduce the existence of full-level Hilbert cusp forms over $\mathbb Q(\sqrt q)$ of weight $k$ with non-vanishing central adjoint $L$-values, for every sufficiently large prime $q\equiv1\pmod4$ and fixed even $k\geq4$.
\end{abstract}

\thanks{This work was supported by the Key R\&D Program of Shandong Province, China (Nos. 2026ZLYS01 and 2026CXPT038).}
\maketitle
\setcounter{tocdepth}{1}

\section{Introduction} \label{sec:intr}
The study of moments of $L$-functions is a central topic in analytic number theory. Asymptotic formulas for such moments provide information on the average of special values and have applications to non-vanishing and subconvexity problems. The asymptotic behavior of these moments, particularly the leading order terms, is predicted by random matrix theory \cite{KS2000}, the theory of multiple Dirichlet series \cite{DGH2003} or the recipe in \cite{KeatingSnaith2005}.

Besides moments of a single family of $L$-functions, it is natural to consider mixed moments involving different $L$-functions attached to the same automorphic form. Such moments measure correlations between the corresponding special values and may reveal arithmetic structures which are not visible when the two families are studied separately. In this paper, we study a mixed moment of symmetric square and adjoint square $L$-functions in the level aspect. As we explain below, this moment can naturally be viewed as a quadratic-twist correlation.

Let $q$ be an odd prime, and let $\chi$ be the primitive real Dirichlet character modulo $q$. Let $k\geq4$ be a fixed integer with $\chi(-1)=(-1)^k$. We denote by $S_k(q,\chi)$ the space of cusp forms of weight $k$, level $q$ and nebentypus $\chi$. Since $\chi$ is primitive, this space admits an orthogonal basis $\mathcal{B}_{k}(q,\chi)$ consisting of newforms. For $f\in \mathcal{B}_{k}(q,\chi)$ having Hecke eigenvalue $\lambda_f(n)$, the two degree three $L$-functions considered here are
\begin{align}\label{sym}
    L(s,\Sym^2f)=L(s,f\otimes f)L(s,\chi)^{-1},
\end{align}
\begin{align}\label{ad}
L(s,\Ad^2f)=L(s,f\otimes\bar{f})\zeta(s)^{-1}.
\end{align}

These two lifts are closely related. Since $\chi$ is quadratic, we have the following isomorphism of automorphic representations:
\[
\Ad^2\pi_f\simeq\Sym^2\pi_f\otimes\chi
\]
At every unramified prime $p\ne q$,
\begin{align*}
    L_p(\Ad^2f,s)=L_{p}(\Sym^2f \otimes\chi,s).
\end{align*} 
In this sense, the mixed moment considered here measures the correlation between the central value of a symmetric-square $L$-function and that of its quadratic twist.

In the present setting, the twisting character is the primitive quadratic nebentypus $\chi$ of $f$, whose conductor is $q$. Thus the Euler factors at $q$ require separate treatment. Moreover, the conductors of \(L(s,\Sym^2 f)\) and \(L(s,\operatorname{Ad}^2 f)\) are $q$ and $q^2$, respectively. Their approximate functional equations therefore have natural lengths $q^{1/2}$ and $q$, leading to different ranges of summation in the subsequent off-diagonal analysis.

We consider the mixed moment 
\begin{align*}
    \mathcal{M}_k(q,\chi)=\sum_{f\in \mathcal{B}_k(q,\chi)}\omega_f^{-1}L(1/2,\Ad^2f)L(1/2,\Sym^2f),
\end{align*}
 where
\begin{equation*}
    \omega_f^{-1}=\frac{\Gamma(k-1)}{(4\pi)^{k-1}\left\| f  \right\|^2 }
\end{equation*}
is the spectral weight. By a standard argument (see, e.g., \cite{topics,DFI2002,HL1994}), we have
\begin{align*}
    \frac{1}{q(\log q)^3}\ll \omega_f^{-1}\asymp \frac{1}{qL(1,\Ad^2f)}\ll \frac{1}{q^{1-\varepsilon}}.
\end{align*}

To state the main term, define 
\[
a_k=2\gamma+
\frac{L_\infty'}{L_\infty}
\left(\frac12,\Ad^2\right),
\]
and
\[
b_k=2\gamma+
\frac{L_\infty'}{L_\infty}
\left(\frac12,\Sym^2\right),
\]
where $\gamma$ denotes Euler's constant and  $L_\infty(s,\Ad^2)$ and $L_\infty(s,\Sym^2)$
are defined in \S~\ref{Preliminaries}, \eqref{ad inf} and \eqref{sym inf}, respectively.
Let

\begin{align*}
\mathcal P_k(q,\chi)
={}&\frac12L(1,\chi)\log^2q+\left\{\frac32L'(1,\chi)
+\left(\frac{a_k}{2}+b_k\right)L(1,\chi)\right\}\log q\\
&+L''(1,\chi)+(a_k+b_k)L'(1,\chi)+a_kb_kL(1,\chi)
.
\end{align*}

Our main result is the following.

\begin{theorem}\label{main thm}
For every $\varepsilon>0$, we have, as $q\to\infty$,
\begin{equation}
        \mathcal{M}_k(q,\chi)=\mathcal {P}_{k}(q,\chi)+O_{k,\varepsilon}(q^{-\frac{1}{48}+\varepsilon}).
    \end{equation}
\end{theorem}

To obtain a non-vanishing result, it remains to show that the main term is not too small. In fact, we prove the following effective lower bound.

\begin{proposition}\label{prop:main-term-lower-bound}
For fixed \(k\geq 4\), the main term satisfies
\[
    \mathcal P_k(q,\chi)\gg_k \log q.
\]
Moreover, the implied constant is effective.
\end{proposition}

This yields the following simultaneous non-vanishing result.

\begin{corollary}\label{cor non-vanishing}
    Given an integer $k\geq 4$, there exists a computable constant $q_k$ such that for any prime $q>q_k$ satisfying $\chi(-1)=(-1)^k$, there exists a cusp form $f\in \mathcal{B}_k(q,\chi)$ such that
    \begin{equation}
        L(1/2,\Ad^2f)L(1/2,\Sym^2f)\ne 0.
    \end{equation}
\end{corollary}

We recall some earlier results on the moments of symmetric square $L$-functions. For newforms having trivial nebentypus and squarefree level, Iwaniec and Michel \cite{IM2001} established an essentially optimal upper bound for the second moment on the critical line. For forms with real primitive nebentypus, Blomer \cite{blomer2008} obtained asymptotic formulas for the first and second moments at the central point, together with a positive-proportion non-vanishing result. Sun \cite{sun2014} subsequently studied the first moment of symmetric-square $L$-functions on the critical line and obtained non-vanishing results.

Mixed moments involving symmetric-square $L$-functions have also been studied extensively. In the level aspect, Munshi and Sengupta \cite{Munshi2018} established an asymptotic formula for the mixed moment of $L(1/2,f)$ and $L(1/2,\Sym^2 f)$, with forms having trivial nebentypus. In previous work, the author \cite{Liu2027} obtained an asymptotic formula  for the mixed moment of $L(1/2,f)$ and $L(1/2,\Sym^2 f)$ in the level aspect with real primitive nebentypus. In the weight aspect, there is a series of work by  Balkanova, Bhowmik, Frolenkov, and Raulf, see \cite{BBFR2019,BBFR2020}. Huang and Li \cite{huang2024mixedmomentsrmgl2} also proved an asymptotic formula for the mixed moments in the spectral aspect.

The question of simultaneous non-vanishing has also received a lot of attention. For example, Michel and VanderKam \cite{MV2002} established simultaneous non-vanishing results for twists of automorphic $L$-functions. Ramakrishnan and Rogawski \cite{RR2005} proved a simultaneous non-vanishing result for $GL(2)\times GL(1)$ and $GL(2)$ $L$-functions. See also \cite{Lsc2015,MG2023,Kummari2024} for related results.

\subsection{An arithmetic application via quadratic
base change}
\label{subsec:arithmetic-application}
The mixed moment in Theorem \ref{main thm} has a natural
interpretation in terms of adjoint $L$-functions
over real quadratic fields. Suppose that $q\equiv 1\pmod 4$, and let $F_q=\mathbb{Q}(\sqrt{q})$. For $f\in \mathcal{B}_k(q,\chi)$, denote by $\pi_f$ the corresponding cuspidal automorphic
representation of $\mathrm{GL}_2(\mathbb{A}_{\mathbb{Q}})$,
and let $\Pi_f=\mathrm{BC}_{F_q/\mathbb{Q}}(\pi_f)$ be its quadratic base change. The compatibility of the adjoint lift with quadratic base change, together with the factorization of base-change $L$-functions, yields
\[
L_{F_q}(s,\Pi_f;\mathrm{Ad}) = L(s,\Ad^2 f)
L(s,\Sym^2 f).
\]

A special feature of the present family is
that the ramification at $q$ disappears
after base change. In fact, $\Pi_f$ is
cuspidal, has trivial central character,
and is unramified at every finite place
of $F_q$; see Section \ref{hilbert proof}. Thus, when $k$ is even, the mixed moment
in Theorem \ref{main thm} can also be regarded as a weighted first moment of central adjoint $L$-values in a distinguished family of full-level Hilbert cusp forms over real quadratic fields with prime discriminant. As a consequence, we obtain the following effective non-vanishing result.

\begin{corollary}
\label{cor:hilbert}
Let $k\geq 4$ be a fixed even integer.
For every sufficiently large prime
$q\equiv1\pmod4$, let $F_q=\mathbb{Q}(\sqrt{q})$. Then there exists a cuspidal automorphic representation $\Pi$ of $\mathrm{PGL}_2(\mathbb{A}_{F_q})$ of weight $k$ and conductor $\mathcal O_{F_q}$, arising from quadratic base change from $\mathbb Q$, such that
\[
L_{F_q}\left(\frac12,\Pi;\mathrm{Ad}\right)
\neq 0.
\]
\end{corollary}

The use of base change to derive arithmetic non-vanishing results from simultaneous non-vanishing is well established; see, for example, Kowalski, Michel and VanderKam \cite{KMV2000} and Michel and VanderKam \cite{MV2002}. In those works, the underlying number field is fixed while the level of the original modular forms tends to infinity, and the applications concern standard $L$-functions of base-change forms. Our setting is different in two respects. First, the quadratic field $F_q$ varies together with the prime level $q$. Second, the ramification of the original family disappears after base change, so that the resulting Hilbert cusp forms have full level.

Moreover, the present application concerns
central values of adjoint $L$-functions. Related non-vanishing results for Hilbert adjoint $L$-functions were obtained by Sugiyama and Tsuzuki \cite{ST2018} in the
level aspect over a fixed totally real field. Here the Hilbert level remains one while the field discriminant tends to infinity.

\subsection{Sketch of the proof}

We now describe the main ingredients in the proof of
Theorem \ref{main thm}. We begin with the approximate functional equations for the two central $L$-values. After separating the terms coming from the ramified prime, whose total contribution is $O(q^{-1/2+\varepsilon})$, we apply the Petersson trace formula. This decomposes the mixed moment into a diagonal term and an off-diagonal term.

The diagonal term is evaluated by Mellin inversion and careful contour shifts. The corresponding double Mellin integral contains the factor
\begin{align*}
    \zeta^{(q)}(1+2u)\zeta^{(q)}(1+2v)
    L(1+u+v,\chi),
\end{align*}
where $\zeta^{(q)}(s)=\zeta(s)(1-q^{-s})$.
The poles at $u=0$ and $v=0$ produce the main term
$\mathcal P_k(q,\chi)$, while the remaining contour integrals contribute $O(q^{-1/12+\varepsilon})$.

For the off-diagonal term, after a smooth dyadic subdivision, a typical block is
\begin{align*}
\mathcal O(M,N,C)
=
\frac1{\sqrt{MN}}
\sum_{\substack{m\asymp M,\ n\asymp N\\(mn,q)=1}}
\mathcal W\!\left(\frac mM\right)
\mathcal V\!\left(\frac nN\right)
\chi(n)
\sum_{c\asymp C}
\frac{S_\chi(m^2,n^2;cq)}{cq}
J_{k-1}\!\left(\frac{4\pi mn}{cq}\right), 
\end{align*}
where $M\ll q^{1/2+\varepsilon}$, $N\ll q^{1+\varepsilon}$.
Throughout the discussion, $q^\varepsilon$ will be harmless. Let
\[
    X=\frac{MN}{Cq},
    \qquad
    F(X)=\frac{X}{(1+X)^{3/2}}.
\]
$X$ measures the size of the Bessel argument on the
corresponding dyadic block.

We first record the trivial bound. Using the Weil bound together with
    $J_{k-1}(x)
    \ll_k
    \frac{x}{(1+x)^{3/2}}$,
we obtain
\begin{align}\label{trivial bound}
    \mathcal{O}(M,N,C)
    &\ll
    q^{\varepsilon}
    \sqrt{\frac{MNC}{q}}\,F(X) =
    q^{\varepsilon}
    \frac{MN}{q}
    \frac{X^{1/2}}{(1+X)^{3/2}}\ll q^{1/2+\varepsilon}.
\end{align}

For $c\geq q$, $ J_{k-1}(x)\ll_k x^{k-1}$, together with  $k\geq4$, gives
\begin{align*}
    \mathcal O_{\geq q}(M,N)
    \ll
    q^\varepsilon
    (MN)^{k-1/2}q^{-2k+2}
    \ll
    q^{-3/4+\varepsilon}.
\end{align*}
We therefore restrict to $c<q$, and in particular, $(c,q)=1$. Then we apply Poisson summation to $n$. After rescaling the smooth weight, a typical dyadic block becomes
\begin{align}\label{eq:after-poisson}
\mathcal{O}(M,N,C)
=
\sqrt{\frac NM}
\sum_m
\mathcal{W}\left(\frac mM\right)
\sum_{\substack{c\asymp C\\(c,q)=1}}
\frac1{(cq)^2}
\sum_{h\in\mathbb Z}
\mathfrak{S}(m,h;cq)\,
I_{m,c}(h),
\end{align}
where
\[
\mathfrak S(m,h;cq)
=
\sum_{a\bmod cq}
\chi(a)
S_\chi(m^2,a^2;cq)
e\!\left(\frac{ah}{cq}\right)
\]
and
\[
I_{m,c}(h)
=
\int_{\mathbb R}
\mathcal V(x)
J_{k-1}\left(\frac{4\pi mNx}{cq}\right)
e\!\left(-\frac{hNx}{cq}\right)\,dx.
\]

For the complete exponential sum, we prove that
\begin{align*}
\mathfrak{S}(m,h;cq)
=
cq\,\chi(-1)
\bigl(
    \chi(h-2m)+\chi(h+2m)
\bigr)
G(h^2-4m^2;c),
\end{align*}
where $G(D;c)$ is a multiplicative arithmetic function which may be viewed as a quadratic-character-type factor in the discriminant $D$. Substituting this into \eqref{eq:after-poisson} gives
\begin{align}\label{eq:poisson-offdiag}
\mathcal{O}(M,N,C)
={}&
\chi(-1)\sqrt{\frac NM}
\sum_m
\mathcal{W}\left(\frac mM\right)
\sum_{\substack{c\asymp C\\(c,q)=1}}
\frac1{cq}
\sum_{h\in\mathbb Z} \notag\\
&\qquad\times
\bigl(
    \chi(h-2m)+\chi(h+2m)
\bigr)
G(h^2-4m^2;c)
I_{m,c}(h).
\end{align}

The quadratic discriminant factors as
$$
h^2-4m^2=(h-2m)(h+2m),
$$
while the twisting character appears through
$$
\chi(h-2m),\qquad \chi(h+2m).
$$
The factorization of $h^2-4m^2$ leads to quadratic bilinear forms, while the character factors $\chi(h\pm2m)$ give rise to incomplete character sums. These two sources of cancellation become effective in complementary ranges of the parameter $N$.

Repeated integration by parts, using the oscillation of the Bessel function, shows that $I_{m,c}(h)$ is
negligible unless $h$ lies in one of the two neighborhoods
\begin{align*}
    |h-2m|
    \ll
    \frac{Cq}{N}q^\varepsilon,\qquad
    |h+2m|
    \ll
    \frac{Cq}{N}q^\varepsilon.
\end{align*}
Thus the effective length of the dual $h$-sum is $Y=\frac{Cq}{N}$. Moreover, in this range the transformed weight is bounded by $q^{\varepsilon} F(X)$.

The two frequencies $h=\pm2m$ are singular, since then
$h^2-4m^2=0$. Since $G(0;c)$ vanishes unless $c$ is a square, their contribution satisfies
\begin{align*}
    \mathcal{O}_{\mathrm{sing}}(M,N,C)
    \ll
    q^\varepsilon\frac{\sqrt{MN}}q
    \ll
    q^{-1/4+\varepsilon}.
\end{align*}

For the remaining frequencies, write 
\begin{align*}
    h=\rho+4ct,
    \qquad
    \rho\bmod 4c.
\end{align*}
For fixed $\rho$, the effective length of the $t$-sum is
\[
    T\asymp\frac qN.
\]
Estimating the $t$-sum trivially and using 
\[
    \sum_{\rho\bmod4c}
    |G(\rho^2-4m^2;c)|
    \ll_\varepsilon
    c^{1+\varepsilon},
\]
we obtain from \eqref{eq:poisson-offdiag} that

\begin{align*}
\mathcal O(M,N,C)
\ll
q^\varepsilon
\sqrt{\frac NM}\,
M C\,
\frac1{Cq}\,
C\,
\frac qN\,
F(X)=
q^\varepsilon
C\sqrt{\frac MN}\,F(X).
\end{align*}
We denote
\[
    B_0
    =
    C\sqrt{\frac MN}\,F(X).
\]
Compared with the Weil-bound estimate \eqref{trivial bound}, the gain is 
\[
\frac{
    \sqrt{MNC/q}\,F(X)
}{
    C\sqrt{M/N}\,F(X)
}
=
\frac{N}{\sqrt{Cq}}.
\]
Thus Poisson summation followed by a trivial treatment of the dual sum gives a saving when $ N>\sqrt{C q}$.
For smaller $N$, however, the main advantage of Poisson summation is the arithmetic structure revealed by \eqref{eq:poisson-offdiag}.

We first exploit the cancellation arising from the quadratic factorization of the discriminant. On the branch near $h=2m$, write
$a=h-2m$, $b=h+2m$.
Then $h^2-4m^2=ab$, $b-a=4m$.
The localization of the dual variable gives $|a|
    \ll
    Y q^{\varepsilon}$,
while $ |b|
    \ll
    (M+Y)q^\varepsilon$.
A similar argument holds for the branch near $h=-2m$.

After separating the smooth variables by Fourier inversion, we apply the quadratic bilinear estimate of Iwaniec and Michel \cite[Proposition 10.1]{IM2001} to obtain
\[
    \mathcal O(M,N,C)
    \ll
    q^\varepsilon
    \sqrt{\frac MN}
    (1+X)^{-1/2}.
\]
Compared with the reference bound $B_0$, the gain is

\begin{align*}
\frac{B_0}
     {\sqrt{M/N}(1+X)^{-1/2}}=
\frac{CX}{1+X}=
\frac{CMN}{Cq+MN}.
\end{align*}

Thus this method saves essentially a factor $C$
when $X\geq1$, while in the complementary range $X\leq1$ it saves essentially $\frac{MN}{q}$.
Using only $M\ll q^{1/2+\varepsilon}$, we obtain the uniform estimate
\begin{align}\label{IMestimate}
    \mathcal O(M,N,C)
    \ll
    q^{1/4+\varepsilon}N^{-1/2}.
\end{align}
The strength of this estimate increases with $N$, and it is therefore
well suited to the larger-$N$ range.

In the complementary range, we exploit the cancellation coming from the oscillation of the quadratic character in \eqref{eq:poisson-offdiag}. With the decomposition
$h=\rho+4ct$ introduced above, and since $(4c,q)=1$, we have
\begin{align*}
    \chi(\rho+4ct\pm2m)=\chi(4c)\chi(t+\alpha_\pm)
\end{align*}
for suitable shifts $\alpha_\pm$ modulo $q$.
By the Burgess bound,
\[
    \sum_{t\leq T}\chi(t+\alpha)
    \ll_\varepsilon
    T^{1/2}q^{3/16+\varepsilon}.
\]
Compared with the trivial bound $T$, Burgess gives a saving factor of
\[
\frac{T}
     {T^{1/2}q^{3/16}}\asymp
q^{5/16}N^{-1/2}.
\]

Applying this saving to $B_0$, and using partial summation to absorb the smooth weight, gives
\[
    \mathcal O(M,N,C)
    \ll
    q^\varepsilon
    CM^{1/2}q^{-5/16}F(X).
\]
Since $CX=\frac{MN}{q}$,
we rewrite this as
\begin{align}\label{burgess}
    \mathcal O(M,N,C)
    &\ll
    q^\varepsilon
    M^{3/2}Nq^{-21/16}
    (1+X)^{-3/2}
    \ll q^\varepsilon
    Nq^{-9/16}.
\end{align}

This source of cancellation becomes more effective as $N$ decreases, and is therefore complementary to the bilinear cancellation above.

We have consequently obtained the two uniform estimates
\eqref{IMestimate} and \eqref{burgess}.
Balancing the two estimates at
\[
    N=q^{1/2+1/24},
\]
yields 
\begin{align*}
    O(q^{-1/48+\varepsilon}).
\end{align*}

The summation over the dyadic parameters introduces only an additional factor $q^\varepsilon$. Together with the diagonal evaluation, the ramified terms, the large-modulus range, and the singular frequencies, this completes the proof of Theorem~\ref{main thm}.

It remains to justify the lower bound for the main term. We rewrite $\mathcal P_k(q,\chi)$ in terms of logarithmic derivatives of the
completed Dirichlet $L$-function $\Lambda(s,\chi)$. The functional
equation and the Hadamard product show that
\[
    \frac{\Lambda''}{\Lambda}(1,\chi)
    \geq
    2\frac{\Lambda'}{\Lambda}(1,\chi),
    \qquad
    \frac{\Lambda'}{\Lambda}(1,\chi)\gg \log q.
\]
This reduces the problem to showing
\[
    L(1,\chi)\frac{\Lambda'}{\Lambda}(1,\chi)\gg1.
\]
If an exceptional real zero $\beta$ exists, then its contribution gives
\[
    \frac{\Lambda'}{\Lambda}(1,\chi)
    \gg \frac1{1-\beta},
\]
while a standard effective argument gives
\[
    L(1,\chi)\gg1-\beta.
\]
If no exceptional zero exists, the corresponding bounds are
\[
    \frac{\Lambda'}{\Lambda}(1,\chi)\gg\log q,
    \qquad
    L(1,\chi)\gg\frac1{\log q}.
\]
Thus in either case
\[
    \mathcal P_k(q,\chi)\gg_k\log q.
\]
In particular, this argument is unconditional and effective.

The arithmetic application follows from quadratic base change.

\subsection{Structure of the paper}
The paper is organized as follows. In \S \ref{Preliminaries} we review necessary preliminaries on automorphic forms and $L$-functions and collect the analytic tools used in the proof. In \S \ref{Initial treatment}, we begin our proof with applying the approximate functional equations and the Petersson trace formula to separate the mixed moment into diagonal and off-diagonal contributions. The diagonal term is evaluated in \S \ref{The diagonal term}. In \S \ref{The off-diagonal contribution} and \S \ref{calculation of an exponential sum}, we apply Poisson summation to the off-diagonal and evaluate the resulting complete exponential sum. After treating the singular frequencies in \S \ref{The singular contribution}, we estimate the remaining contribution by the Iwaniec–Michel bilinear bound in \S \ref{largeN} and by the Burgess bound in \S \ref{smallN}. \S \ref{Optimization of the Parameters} combines the two off-diagonal estimates and
completes the proof of the asymptotic formula, while \S \ref{a lower bound of the main term}
establishes the effective lower bound for the main term and proves
the non-vanishing corollary. Finally, in \S \ref{hilbert proof}, we prove the arithmetic application
via quadratic base change.

\section{Preliminaries}\label{Preliminaries}
Throughout the paper, let $q$ be an odd prime and let $\chi$ be the
primitive quadratic character modulo $q$. We fix an integer $k\geq 4$
satisfying $\chi(-1)=(-1)^k$. The notation $m\mid q^\infty$ means that $m$ is a nonnegative integral
power of $q$. All implied constants may depend on the fixed weight $k$.

\subsection{Cusp forms and the Petersson trace formula}

Let $\mathcal B_k(q,\chi)$ be an orthogonal basis of Hecke-normalized
newforms in $S_k(q,\chi)$. Let $e(x)=e^{2\pi i x}$. Each $f\in\mathcal B_k(q,\chi)$ has a Fourier expansion
$$
    f(z)=\sum_{n\geq 1}\lambda_f(n)n^{(k-1)/2}e(nz),
    \qquad \lambda_f(1)=1.
$$
The Hecke eigenvalues satisfy
\begin{equation}\label{heckerelation}
    \lambda_f(m)\lambda_f(n)
    =
    \sum_{d\mid(m,n)}
    \chi(d)\lambda_f\left(\frac{mn}{d^2}\right)
\end{equation}
for all $m,n\geq 1$, and
\begin{equation}\label{dualoflambda}
    \overline{\lambda_f(n)}
    =
    \overline{\chi(n)}\lambda_f(n),
    \qquad (n,q)=1.
\end{equation}

The Hecke $L$-function
$$
    L(s,f)=\sum_{n\geq 1}\frac{\lambda_f(n)}{n^s},
    \qquad \Re s>1,
$$
extends to an entire function. With
\[
    L_\infty(s,f)
    =
    (2\pi)^{-s}\Gamma\left(s+\frac{k-1}{2}\right),
\]
its completion is
\[
    \Lambda(s,f)
    =
    q^{s/2}L_\infty(s,f)L(s,f).
\]
It satisfies
\[
    \Lambda(s,f)
    =
    \varepsilon_f\Lambda(1-s,\bar f),
    \qquad |\varepsilon_f|=1,
\]
where $\bar f$ denotes the dual newform, characterized by
$\lambda_{\bar f}(n)=\overline{\lambda_f(n)}$.

The following form of the Petersson trace formula will be used
throughout; see \cite[Theorem 14.5]{ikanalytic}.

\begin{lemma}\label{petersson}
For $m,n\geq 1$, we have
\[
    \sum_{f\in\mathcal B_k(q,\chi)}
    \omega_f^{-1}
    \overline{\lambda_f(m)}\lambda_f(n)
    =
    \delta_{m,n}
    +
    2\pi i^{-k}
    \sum_{\substack{c\geq 1\\q\mid c}}
    \frac{S_\chi(m,n;c)}{c}
    J_{k-1}\left(\frac{4\pi\sqrt{mn}}{c}\right),
\]
where
$$
    S_\chi(m,n;c)
    =
    \sum_{\substack{d\bmod c\\(d,c)=1}}
    \chi(d)e\left(\frac{md+n\bar d}{c}\right),
$$
and $\bar d$ denotes the multiplicative inverse of $d$ modulo $c$.
\end{lemma}

\subsection{Symmetric-square and adjoint $L$-functions}
We use the classical theory of newforms and Rankin-type convolutions to establish the Euler factors and functional equations needed.

Consider $\lambda_f(q)$, the newform theory gives $|\lambda_f(q)|=1$, and
\begin{equation*}
 \lambda_f(q^r)=\lambda_f(q)^r\qquad(r\geq0).
\end{equation*}

We first recall a specialization of the Rankin-type functional equation of Li \cite[Theorem 2.2 and Corollary 4.10]{Li1979}. For $g=f$ or $g=\bar f$, let
\begin{equation}
 \mathcal D_{f,g}(s)=\zeta^{(q)}(2s)
 \sum_{n\geq1}\frac{\lambda_f(n)\overline{\lambda_g(n)}}{n^s},
\end{equation}
and introduce the correction factor at $q$
\begin{equation}
 \vartheta_{f,g}(s)=1-\overline{\lambda_f(q)}\lambda_g(q) q^{-s},\qquad
 L(s,f\times\bar g)=\frac{\mathcal D_{f,g}(s)}{\vartheta_{f,g}(s)}.
\end{equation}

In our setting the functional equation
\cite[Theorem 2.2 and Corollary 4.10]{Li1979} specializes to
\begin{equation}\label{rankin selberg fe}
 \Lambda(s,f\times\bar g)=\Lambda(1-s,f\times\bar g),\qquad\Lambda(s,f\times\bar{g})=q^s(2\pi)^{-2s}\Gamma(s)\Gamma(s+k-1)L(s,f\times\bar g).
\end{equation}

For $g=\bar f$, the local part at $q$ of $\mathcal D_{f,\bar f}(s)$ is
\[
 \sum_{r\geq0}\lambda_f(q^r)
 \overline{\lambda_{\bar f}(q^r)}q^{-rs}
 =\sum_{r\geq0}\lambda_f(q)^{2r}q^{-rs}
 =\frac{1}{1-\lambda_f(q)^2q^{-s}}.
\]
Since $\vartheta_{f,\bar f}(s)=1-\overline{\lambda_f(q)}^{\,2}q^{-s}$,
the local factor of $L(s,f\times f)$ is therefore
\begin{equation*}
 L_q(s,\Sym^2f)
 =\frac{1}{(1-\lambda_f(q)^2q^{-s})(1-\overline{\lambda_f(q)}^{\,2}q^{-s})},
\end{equation*}
by recalling that $L_q(s,\chi)=(1-\chi(q)q^{-s})^{-1}=1$.

When $g=f$, the local part of $\mathcal D_{f,f}$ is
$(1-q^{-s})^{-1}$ and $\vartheta_{f,f}(s)=1-q^{-s}$.
Hence the local factor of $L(s,f\times\bar f)$ is $(1-q^{-s})^{-2}$.
After removing the Euler factor of $\zeta(s)$ at $q$, we obtain
\begin{equation*}
 L_q(s,\Ad^2f)=(1-q^{-s})^{-1}.
\end{equation*}
Define $b_f(q^r)$ by
\begin{equation}
 \sum_{r\geq0}b_f(q^r)X^r
 =\frac{1}{(1-\lambda_f(q)^2X)(1-\overline{\lambda_f(q)}^{\,2}X)},\qquad
 b_f(q^r)=\sum_{j=0}^r\lambda_f(q)^{2j} \overline{\lambda_f(q)}^{\,2(r-j)}.
\end{equation}
Then $b_f(1)=1$ and $|b_f(q^r)|\leq r+1$.

At $p\nmid q$, let $\alpha_f(p),\beta_f(p)$ be the Satake parameters, with
$\alpha_f(p)+\beta_f(p)=\lambda_f(p)$ and
$\alpha_f(p)\beta_f(p)=\chi(p)$.
We define the unramified factors by
\[
 \begin{aligned}
 L_p(s,\Sym^2f)
 &=\frac{1}{(1-\alpha_f(p)^2p^{-s})(1-\chi(p)p^{-s})
                  (1-\beta_f(p)^2p^{-s})},\\
 L_p(s,\Ad^2f)
 &=\frac{1}{(1-\alpha_f(p)\beta_f(p)^{-1}p^{-s})(1-p^{-s})(1-\beta_f(p)\alpha_f(p)^{-1}p^{-s})}.
 \end{aligned}
\]
Then the Hecke relation gives the Dirichlet series, for $\Re s>1$,
\begin{equation}
 L(s,\Sym^2 f)
 =\zeta^{(q)}(2s)\sum_{r\geq0}\frac{b_f(q^r)}{q^{rs}}
 \sum_{\substack{n\geq1\\(n,q)=1}}\frac{\lambda_f(n^2)}{n^s},
\end{equation}
and
\begin{equation}
 L(s,\Ad^2 f)
 =\zeta^{(q)}(2s)\sum_{r\geq0}\frac{1}{q^{rs}}
 \sum_{\substack{n\geq1\\(n,q)=1}}
 \frac{\overline{\chi(n)}\lambda_f(n^2)}{n^s}.
\end{equation}

Let
\[
    \nu=\frac{1-\chi(-1)}{2}\in\{0,1\},
\]
and 
\begin{equation}\label{sym inf}
 L_\infty(s,\Sym^2)
 =2^{-s}\pi^{-3s/2}\Gamma(s+k-1)
 \Gamma\!\left(\frac{s+1-\nu}{2}\right),
\end{equation}
\begin{equation}\label{ad inf}
 L_\infty(s,\Ad^2)
 =2^{-s}\pi^{-3s/2}\Gamma(s+k-1)
 \Gamma\!\left(\frac{s+1}{2}\right),
\end{equation}
The completed $L$-functions are
\begin{align*}
\Lambda(s,\Sym^2 f)
&=q^{s/2}L_\infty(s,\Sym^2)L(s,\Sym^2 f),\\
\Lambda(s,\Ad^2 f)
&=q^sL_\infty(s,\Ad^2)L(s,\Ad^2 f).
\end{align*}

By \eqref{rankin selberg fe}, the functional equations of Dirichlet $L$-function and Riemann zeta function, together with the duplication formula for the Gamma function, we conclude that
\begin{equation}\label{sym fe}
\Lambda(s,\Sym^2 f)
=\Lambda(1-s,\Sym^2 f),
\end{equation}
and
\begin{equation}\label{ad fe}
\Lambda(s,\Ad^2 f)
=\Lambda(1-s,\Ad^2 f).
\end{equation}
\subsection{Approximate functional equation}
To study the central values $L(1/2,\Ad^2f)$ and $L(1/2,\Sym^2f)$, we employ the approximate functional equations, which express these values as essentially finite sums with rapidly decaying weight functions.
Let $G_1(u)=G_2(u)=1-4u^2$; these are even entire functions with $G_j(0)=1$ and $G_j(\pm1/2)=0$, $j=1,2$. The last condition cancels possible poles at $s=0,1$ in the symmetric-square case .

\begin{lemma}\label{ad afe lemma}
We have
\begin{equation}
 L\left(1/2,\Ad^2f\right)
 =2\sum_{\substack{n\geq1\\(n,q)=1}}
 \frac{\overline{\chi(n)}\lambda_f(n^2)}{\sqrt n}
 \sum_{r\geq0}\frac{1}{q^{r/2}}
 V\!\left(\frac{q^rn}{q}\right),
\end{equation}
where
\[
 V(y)=\frac{1}{2\pi i}\int_{(1)}
 \frac{L_\infty(\frac{1}{2}+u,\Ad^2)}
 {L_\infty(\frac{1}{2},\Ad^2)}
 \zeta^{(q)}(1+2u)\frac{G_1(u)}{u}y^{-u}\,du.
\]
For every $B,\varepsilon>0$,
\begin{equation}
 V(y)\ll_{B,\varepsilon,k}(1+y^{-1})^\varepsilon(1+y)^{-B}.
\end{equation}
\end{lemma}
\begin{proof}
See \cite[Theorem 5.3]{ikanalytic}.
\end{proof}

\begin{lemma}\label{sym afe lemma}
For every fixed $A>0$, uniformly in $f$, we have
\begin{equation}\label{sym afe}
 L\!\left(\tfrac12,\Sym^2f\right)
 =2\sum_{\substack{n\geq1\\(n,q)=1}}
 \frac{\lambda_f(n^2)}{\sqrt n}
 W\!\left(\frac{n}{\sqrt q}\right)+O_{A,k}(q^{-A}),
\end{equation}
where
\[
 W(y)=\frac{1}{2\pi i}\int_{(1)}
 \frac{L_\infty(\frac12+u,\Sym^2)}
 {L_\infty(\frac12,\Sym^2)}
 \zeta^{(q)}(1+2u)\frac{G_2(u)}{u}y^{-u}\,du,
\]
and for every $B,\varepsilon>0$,
\begin{equation}\label{W bound}
 W(y)\ll_{B,\varepsilon,k}(1+y^{-1})^\varepsilon(1+y)^{-B}.
\end{equation}
\end{lemma}
\begin{proof}
By \eqref{sym fe} and a standard argument as \cite[Theorem 5.3]{ikanalytic}, we have
\[
 L\!\left(\tfrac12,\Sym^2f\right)
 =2\sum_{r\geq0}\frac{b_f(q^r)}{q^{r/2}}
 \sum_{\substack{n\geq1\\(n,q)=1}}
 \frac{\lambda_f(n^2)}{\sqrt n}
 W\!\left(\frac{q^rn}{\sqrt q}\right),
\]
where $W$ satisfies \eqref{W bound}.
For $r\geq1$ we have $q^rn/\sqrt q\geq\sqrt{q}$.
Using $|b_f(q^r)|\leq r+1$, the Deligne bound
$|\lambda_f(n^2)|\ll_\varepsilon        n^\varepsilon$, and rapid decay of $W$, for any $B>1$ the total contribution
from $r\geq1$ is
\[
 \ll_{B,k,\varepsilon} q^{B/2+\varepsilon}
 \sum_{r\geq1}(r+1)q^{-r(B+1/2)}
 \sum_{n\geq1}n^{-B-1/2+\varepsilon}
 \ll q^{-B/2-1/2+\varepsilon}.
\]
Taking $B$ sufficiently large gives \eqref{sym afe}.
\end{proof}

\subsection{Bessel functions}

To handle the oscillatory integrals arising in
\S \ref{The off-diagonal contribution}, we use
the following decomposition of $J_{\kappa}(x)$;
see \cite[p.~206]{watson1995} and
\cite[Sec.~4]{IM2001}.

\begin{lemma}\label{besselfunction}
Let $\kappa$ be a fixed positive integer.
There exists a smooth complex-valued function
$W(x)$ such that
\begin{equation}
J_\kappa(x)
=e^{ix}W(x)+e^{-ix}\overline{W(x)}
\end{equation}
for all $x>0$. Moreover, for every $j\geq 0$,
\begin{equation}\label{upper bound of W}
x^j W^{(j)}(x)
\ll_{j,\kappa}
\frac{x}{(1+x)^{3/2}}.
\end{equation}
\end{lemma}

\begin{proof}
Let $\eta$ be a fixed real-valued smooth function with $\eta(x)=0$ for $x\leq 1$ and $\eta(x)=1$ for $x\geq 2$.
Let
\[
W(x)=\frac{e^{-ix}}{2}
\left((1-\eta(x))J_\kappa(x)
+\eta(x)H_\kappa^{(1)}(x)\right).
\]
The identity follows from
$H_\kappa^{(1)}+H_\kappa^{(2)}=2J_\kappa$.
For $x\leq 1$, the derivative bounds follow from
the Taylor expansion of $J_\kappa$.
For $x\geq 2$, they follow from the standard
Hankel asymptotic expansion and its derivative
bounds; see \cite[Secs. 10.2, 10.4, 10.17]{DLMF}.
The transition region $1\leq x\leq 2$
is handled by smoothness.
\end{proof}

\subsection{Oscillatory integrals}
Let $\mathcal F$ be an index set and
$X=X_T:\mathcal F\to\mathbb R_{\geq1}$ be a function of
$T\in\mathcal F$. A family $\{w_T\}_{T\in\mathcal F}$ of smooth
functions supported on a product of dyadic intervals in
$\mathbb R_{>0}^d$ is called $X$-inert if for each
$\boldsymbol j=(j_1,\ldots,j_d)\in\mathbb Z_{\geq0}^d$ we have
\begin{equation}\label{eq:inert-definition}
 \begin{split}
 C_\mathcal F(j_1,\ldots,j_d)
 :=\sup_{T\in\mathcal F}\sup_{(x_1,\ldots,x_d)\in\mathbb R_{>0}^d}
 \bigl|X_T^{-j_1-\cdots-j_d}x_1^{j_1}\cdots x_d^{j_d}
 w_T^{(j_1,\ldots,j_d)}(x_1,\ldots,x_d)\bigr|<\infty.
 \end{split}
\end{equation}
We will frequently show that oscillatory integrals are very small
using integration by parts and analyze their main contributions. We
quote here a useful lemma from
\cite[Lemma~8.1]{BKY13} and
\cite[Main Theorem]{KPY19}.

\begin{lemma}\label{lem:nonstationary-phase}
Suppose that $w=w_T(t)$ is a family of $X$-inert functions, with
compact support on $[Z,2Z]$, so that for all $j=0,1,\ldots$ we
have the bound $w^{(j)}(t)\ll(Z/X)^{-j}$. Also suppose that
$\phi$ is smooth and satisfies, for $j=2,3,\ldots$,
$\phi^{(j)}(t)\ll Y/Z^j$ for some $R\geq1$ with $Y/X\geq R$
and all $t$ in the support of $w$. Let
\begin{equation}\label{eq:oscillatory-integral}
 I=\int_{-\infty}^{\infty}w(t)e^{i\phi(t)}\,dt.
\end{equation}
If $|\phi'(t)|\gg Y/Z$ for all $t$ in the support of $w$,
then $I\ll_A ZR^{-A}$ for $A$ arbitrarily large.
\end{lemma}
\begin{proof}
See \cite{BKY13,KPY19}.
\end{proof}

\subsection{Auxiliary estimates}
\subsubsection{Second moment of symmetric-square $L$-functions}
We will need the following bound for the second moment of symmetric
square $L$-functions, which can be deduced directly from
\cite[Theorem 1]{blomer2008}.

\begin{proposition}\label{second moment}
For prime $q$ and fixed $k\geq4$, we have
\begin{equation}
 \sum_{f\in \mathcal{B}_k(q,\chi)}\omega_f^{-1}
 \bigl|L(\tfrac12,\Sym^2f)\bigr|^2
 \ll_{k,\varepsilon}q^\varepsilon.
\end{equation}
\end{proposition}

\subsubsection{Burgess bound}
We have the following upper bound for character sums. Let
\[
 S_H(N)=\sum_{m=N+1}^{N+H}\chi(m),
\]
where $N$ and $H$ are arbitrary.
\begin{lemma}[\cite{Burgess1962,Burgess1963}]\label{lem:burgess}
If $p$ is a prime and $\chi$ is a non-principal character modulo
$p$, and if $H$ and $r$ are arbitrary positive integers, then
\begin{equation}\label{eq:burgess-bound}
 S_H(N)\ll H^{1-1/r}p^{(r+1)/(4r^2)}\log p.
\end{equation}
\end{lemma}
Taking $r=2$, we have $S_H(N)\ll H^{1/2}p^{3/16}\log p$,
which we will use in \S \ref{smallN}.

\subsubsection{Weyl bound of Dirichlet $L$-functions}
We also need the upper bound for the Dirichlet $L$-functions.
\begin{lemma}[\cite{petrowyoung2020}, Corollary~1.3]\label{lem:weyl-dirichlet}
Suppose $\chi$ has cubefree conductor $q$. Then
\begin{equation}\label{eq:weyl-dirichlet}
 \bigl|L(\tfrac12+it,\chi)\bigr|
 \ll_\varepsilon q^{1/6+\varepsilon}
 (1+|t|)^{1/6+\varepsilon}.
\end{equation}
\end{lemma}

\textbf{Notation.}
Throughout the paper, $\varepsilon$ is an arbitrarily small positive number that may change from line to line.
We use $y\asymp Y$ to denote that $c_1 Y\leq y\leq c_2 Y$ for some positive constants $c_1$ and $c_2$. We say the contribution is negligible if it is $\ll_B q^{-B}$ for an arbitrary constant $B>0$.

\section{Initial treatment}\label{Initial treatment}
We first separate the contributions from the ramified prime $q$ in the approximate functional equations, and then apply the Petersson trace formula.

By Lemma \ref{ad afe lemma}, separating $r=0,1$ in the sum over powers of $q$ of the approximate equation gives
\begin{align*}
 L\left(1/2,\Ad^2 f\right)
 &=2\sum_{\substack{n\ge1\\(n,q)=1}}
 \frac{\chi(n)\lambda_f(n^2)}{\sqrt n}
 V\left(\frac nq\right)
 +\frac{2}{\sqrt{q}}\sum_{\substack{n\ge1\\(n,q)=1}}
 \frac{\chi(n)\lambda_f(n^2)}{\sqrt n}V(n)
 +O_A(q^{-A}).
\end{align*}

Together with Lemma \ref{sym afe lemma}, we obtain
\begin{equation*}
 \mathcal{M}_k(q,\chi)=S_1+S_2+O_A(q^{-A}),
\end{equation*}
where
\begin{align*}
&S_1=4\sum_{f\in \mathcal{B}_k{(q,\chi)}}\omega_f^{-1}\sum_{\substack{n\geq 1\\(n,q)=1}}\frac{\lambda_f(n^2)\overline{\chi(n)}}{\sqrt{n}}V\left(\frac{n}{q}\right)\sum_{\substack{m\geq1\\(m,q)=1}}\frac{\lambda_f(m^2)}{\sqrt{m}}W\left(\frac{m}{\sqrt{q}}\right),\\
&S_2=2q^{-1/2}\sum_{f\in \mathcal{B}_k{(q,\chi)}}\omega_f^{-1}L(1/2,\Sym^2f)\sum_{\substack{n\geq 1\\(n,q)=1}}\frac{\lambda_f(n^2)\overline{\chi(n)}}{\sqrt{n}}V\left(n\right)
\end{align*}

For $S_2$, by Cauchy--Schwarz inequality, we have
\begin{align*}
    S_2\ll q^{-1/2}\left( \sum_{f\in \mathcal{B}_k{(q,\chi)}}\omega_f^{-1}\left|L(1/2,\Sym^2f)\right|^{2}\sum_{f\in \mathcal{B}_k{(q,\chi)}}\omega_f^{-1}\left|\sum_{\substack{n\geq 1\\(n,q)=1}}\frac{\lambda_f(n^2)\overline{\chi(n)}}{\sqrt{n}}V\left(n\right)\right|^2\right)^{\frac{1}{2}}.
\end{align*}

By the rapid decay of $V$ and the Deligne bound,
\[
\sum_{\substack{n\geq1\\(n,q)=1}}
\frac{\lambda_f(n^2)\overline{\chi(n)}}{\sqrt n}V(n)
\ll_{k,\varepsilon}1.
\]
Together with
\[
\sum_{f\in\mathcal B_k(q,\chi)}\omega_f^{-1}\ll q^\varepsilon,
\]
and the second moment of $L(1/2,\Sym^2f)$ (proposition \ref{second moment}), we get 
\begin{equation}\label{upper bound of S2}
S_2\ll q^{-1/2+\varepsilon}.
\end{equation}

For $S_1$, recalling that $\chi$ is real, we have $\lambda_f(m^2)=\chi(m^2)\overline{\lambda_f(m^2)}=\overline{\lambda_f(m^2)}$. Then we change the order of summation and get
\begin{align*}
S_1=4\sum_{\substack{n\geq1\\(n,q)=1}}\frac{\overline{\chi(n)}}{\sqrt{n}}V\left(\frac{n}{q}\right)\sum_{\substack{m\geq1\\(m,q)=1}}\frac{1}{\sqrt{m}}W\left(\frac{m}{\sqrt{q}}\right)\sum_{f\in \mathcal{B}_k{(q,\chi)}}\omega_f^{-1}\overline{\lambda_f(m^2)}\lambda_f(n^2).
\end{align*}

Then applying the Petersson trace formula, we get
\begin{align*}
    S_1=\mathcal{D}+2\pi i^{-k}\mathcal{O},
\end{align*}
where
\begin{align}\label{D}
\mathcal{D}=4\sum_{(n,q)=1}\frac{\overline{\chi(n)}}{n}V\left(\frac{n}{q}\right)W\left(\frac{n}{\sqrt{q}}\right)
\end{align}
is the diagonal contribution and 
\begin{align}\label{O}
    \mathcal{O}=4\sum_{\substack{n=1\\(n,q)=1}}^{\infty}\frac{\chi(n)}{\sqrt{n}}V\left(\frac{n}{q}\right)\sum_{\substack{m=1\\(m,q)=1}}^{\infty}\frac{1}{\sqrt{m}}W\left(\frac{m}{\sqrt{q}}\right)\sum_{c=1}^{\infty}\frac{S_{\chi}(m^2,n^2;cq)}{cq}J_{k-1}\left(\frac{4\pi mn}{cq}\right)
\end{align}
is the off-diagonal contribution.

\section{Evaluation of the diagonal term}\label{The diagonal term}
We first evaluate the diagonal contribution $\mathcal D$. By definition of $V$ and $W$, we get
\begin{align*}
     \mathcal{D}=4\frac{1}{(2\pi i)^2}\int_{(1)}\int_{(1)}\frac{L_{\infty}(1/2+u, \Ad^2)}{L_{\infty}(1/2, \Ad^2)}\frac{L_{\infty}(1/2+v, \Sym^2)}{L_{\infty}(1/2,\Sym^2)}q^{u+\frac{v}{2}}\times\\
     \zeta^{(q)}(1+2u)\zeta^{(q)}(1+2v)L(1+u+v,\overline{\chi})\frac{G_1(u)}{u}\frac{G_2(v)}{v}dudv.
\end{align*}
Since $\chi$ is real, we may replace $\overline{\chi}$ by $\chi$
throughout this section. 

We first shift the $u$-contour to $\Re u=-1/2+\varepsilon$. The only pole crossed is the double pole at $u=0$. Hence  
\begin{align*}
    \mathcal{D}=R_1+I_1,
\end{align*}
where
\begin{align*}
    R_1&=4\frac{1}{2\pi i}\int_{(1)}\frac{L_{\infty}(1/2+v, \Sym^2)}{L_{\infty}(1/2,\Sym^2 )}q^{\frac{v}{2}}\zeta^{(q)}(1+2v)\frac{G_2(v)}{v}\\ 
 &\times\Bigg[ \frac{1-q^{-1}}2L'(1+v,\chi)+\Bigg\{ \frac{1-q^{-1}}2 \Bigg( \log q +\frac{L_{\infty}^{'}(1/2,\Ad^2)}{L_{\infty}(1/2,\Ad^2)}\Bigg) +(1-q^{-1})\gamma +\frac{\log q}{q} \Bigg\} L(1+v,\chi) \Bigg]dv
\end{align*}
and
\begin{align*}
    I_1=4\frac{1}{(2\pi i)^2}\int_{(1)}\int_{(-1/2+\varepsilon)}\frac{L_{\infty}(1/2+u, \Ad^2)}{L_{\infty}(1/2, \Ad^2)}\frac{L_{\infty}(1/2+v, \Sym^2)}{L_{\infty}(1/2,\Sym^2 )}q^{u+\frac{v}{2}}\times\\
     \zeta^{(q)}(1+2u)\zeta^{(q)}(1+2v)L(1+u+v,\overline{\chi})\frac{G_1(u)}{u}\frac{G_2(v)}{v}dudv.
\end{align*}

Here we used the expansions
\[
q^u=1+u\log q+O(u^2),
\qquad
L(1+u+v,\chi)
=
L(1+v,\chi)+uL'(1+v,\chi)+O(u^2),
\]
together with
\[
\zeta^{(q)}(1+2u)
=
\frac{1-q^{-1}}{2u}
+(1-q^{-1})\gamma
+\frac{\log q}{q}
+O(u),
\]
which follows from $\zeta^{(q)}(1+2u)=\left(1-q^{-1-2u}\right)\zeta(1+2u)$.
Consequently,
\begin{align*}
&
\frac{\zeta^{(q)}(1+2u)}{u}
\frac{L_\infty(1/2+u,\Ad^2)}
     {L_\infty(1/2,\Ad^2)}
\\
&\qquad=
\frac{1-q^{-1}}{2u^2}
+
\Bigg(
(1-q^{-1})\gamma
+\frac{\log q}{q}
+
\frac{1-q^{-1}}{2}
\frac{L_\infty'(1/2,\Ad^2)}
     {L_\infty(1/2,\Ad^2)}
\Bigg)\frac1u
+O(1).
\end{align*}

We next evaluate $R_1$. Move the line of $v$-integration to $\Re v=-1/2+\varepsilon$. Since $\chi$ is non-principal, $L(1+v,\overline{\chi})$ is holomorphic, the only pole crossed is the double pole at $v=0$.
To compute the residue, we use 
\[
q^{v/2}
=
1+\frac12v\log q+O(v^2),
\]
\[
\frac{L_\infty(1/2+v,\Sym^2)}
     {L_\infty(1/2,\Sym^2)}
=
1+
v\frac{L_\infty'(1/2,\Sym^2)}
       {L_\infty(1/2,\Sym^2)}
+O(v^2),
\]
\[
L(1+v,\chi)
=
L(1,\chi)+vL'(1,\chi)+O(v^2),
\]
and
\[
L'(1+v,\chi)
=
L'(1,\chi)+vL''(1,\chi)+O(v^2).
\]
Since $G_2(v)=1+O(v^2)$, it does not contribute to the linear term.

Recalling the definitions of $a_k$ and $b_k$,
the residue at $v=0$ is
\begin{align}
\mathrm{Res}
={}&(1-q^{-1})^2
\Bigg[
L''(1,\chi)
+\left(\frac32\log q+a_k+b_k
+\frac{4\log q}{q-1}\right)L'(1,\chi)
\nonumber\\
&+\left(\log q+a_k+\frac{2\log q}{q-1}\right)
\left(\frac12\log q+b_k+\frac{2\log q}{q-1}\right)
L(1,\chi)
\Bigg]
\nonumber\\
={}&\mathcal P_k(q,\chi)
+O_k(q^{-1}\log^3 q),
\label{diag-residue}
\end{align}
where we have used the standard bounds
$L^{(j)}(1,\chi)\ll_j(\log q)^{j+1}$
for $j=0,1,2$.

Hence
\[
R_1=\mathrm{Res}+R_2,
\]
where
\begin{align}
R_2
=&\,
\frac{4}{2\pi i}
\int_{(-1/2+\varepsilon)}
q^{v/2}
\frac{L_\infty(1/2+v,\Sym^2)}
     {L_\infty(1/2,\Sym^2)}
\zeta^{(q)}(1+2v)
\frac{G_2(v)}{v}
\nonumber\\
&\times
\Bigg[
\frac{1-q^{-1}}{2}L'(1+v,\chi)
\nonumber\\
&\qquad+
\Bigg\{
\frac{1-q^{-1}}{2}
\left(
\log q+
\frac{L_\infty'(1/2,\Ad^2)}
     {L_\infty(1/2,\Ad^2)}
\right)
+
(1-q^{-1})\gamma
+
\frac{\log q}{q}
\Bigg\}
L(1+v,\chi)
\Bigg]
\,dv.
\label{diag-R2}
\end{align}

We now move the $v$-contour in $I_1$ to
$\Re v=-1/2+\varepsilon$.
The only pole crossed is the double pole at $v=0$,
and hence
\[
I_1=I_{1,\mathrm{res}}+I_2,
\]
where
\begin{align}
I_{1,\mathrm{res}}
=&\,
\frac{4}{2\pi i}
\int_{(-1/2+\varepsilon)}
q^u
\frac{L_\infty(1/2+u,\Ad^2)}
     {L_\infty(1/2,\Ad^2)}
\zeta^{(q)}(1+2u)
\frac{G_1(u)}{u}
\nonumber\\
&\times
\Bigg[
\frac{1-q^{-1}}{2}L'(1+u,\chi)
\nonumber\\
&\qquad+
\Bigg\{
\frac{1-q^{-1}}{2}
\left(
\frac12\log q+
\frac{L_\infty'(1/2,\Sym^2)}
     {L_\infty(1/2,\Sym^2)}
\right)
+
(1-q^{-1})\gamma
+
\frac{\log q}{q}
\Bigg\}
L(1+u,\chi)
\Bigg]
\,du,
\label{diag-I1res}
\end{align}
and
\begin{align}
I_2
=&\,
\frac{4}{(2\pi i)^2}
\int_{(-1/2+\varepsilon)}
\int_{(-1/2+\varepsilon)}
\frac{L_\infty(1/2+u,\Ad^2)}
     {L_\infty(1/2,\Ad^2)}
\frac{L_\infty(1/2+v,\Sym^2)}
     {L_\infty(1/2,\Sym^2)}
\nonumber\\
&\times
q^{u+v/2}
\zeta^{(q)}(1+2u)
\zeta^{(q)}(1+2v)
L(1+u+v,\chi)
\frac{G_1(u)}{u}
\frac{G_2(v)}{v}
\,du\,dv.
\label{diag-I2}
\end{align}

It remains to estimate $R_2$, $I_{1,\mathrm{res}}$ and
$I_2$. By Stirling's formula, for any $B>0$,
\begin{align*}
&q^u
\frac{L_\infty(1/2+u,\Ad^2)}
     {L_\infty(1/2,\Ad^2)}
\zeta^{(q)}(1+2u)
\frac{G_1(u)}{u}
\ll_{k,\varepsilon,B}
q^{-1/2+\varepsilon}
(1+|\Im u|)^{-B},
\end{align*}
on $\Re u=-1/2+\varepsilon$, while
\begin{align*}
&q^{v/2}
\frac{L_\infty(1/2+v,\Sym^2)}
     {L_\infty(1/2,\Sym^2)}
\zeta^{(q)}(1+2v)
\frac{G_2(v)}{v}
\ll_{k,\varepsilon,B}
q^{-1/4+\varepsilon}
(1+|\Im v|)^{-B},
\end{align*}
on $\Re v=-1/2+\varepsilon$.

Using the Weyl bound for Dirichlet $L$-functions and Cauchy's integral formula for the derivative, we obtain
\begin{align*}
L^{(j)}
\left(
\frac12+\varepsilon+it,\chi
\right)
\ll_\varepsilon
q^{1/6+\varepsilon}(1+|t|)^A,
\qquad j=0,1,
\end{align*}
for some fixed $A>0$.
Therefore
\begin{equation}
R_2
\ll_{k,\varepsilon}
q^{-1/12+\varepsilon}.
\label{diag-R2-bound}
\end{equation}
Similarly,
\begin{equation}
I_{1,\mathrm{res}}
\ll_{k,\varepsilon}
q^{-1/3+\varepsilon}.
\label{diag-I1res-bound}
\end{equation}

Finally, on the contours in $I_2$ we have $\Re(1+u+v)=2\varepsilon$. By the convexity bound,
\[
L(2\varepsilon+it,\chi)
\ll_\varepsilon
\big(q(1+|t|)\big)^{1/2-\varepsilon}.
\]
Together with Stirling's formula, this gives
\begin{equation}\label{diag-I2-bound}
I_2
\ll_{k,\varepsilon}
q^{-1/4+\varepsilon}.
\end{equation}

Combining
\eqref{diag-residue},
\eqref{diag-R2-bound},
\eqref{diag-I1res-bound},
and
\eqref{diag-I2-bound},
we conclude that
\begin{equation}\label{diag-final}
\mathcal D
=\mathcal P_k(q,\chi)
+O_{k,\varepsilon}(q^{-1/12+\varepsilon}).
\end{equation}

\section{The off-diagonal contribution}\label{The off-diagonal contribution}
We take a smooth dyadic subdivision of the $m$ and $n$ sums. This leads us to sums of type
\begin{align}\label{before poisson}
(MN)^{-1/2}\sum_{\substack{n\geq1\\(n,q)=1}}
\sum_{\substack{m\geq1\\(m,q)=1}}\mathcal{V}\left(\frac{n}{N}\right)\mathcal{W}\left(\frac{m}{M}\right)\sum_{c\geq 1}\frac{\overline{\chi(n)}S_{\chi}(m^2,n^2;cq)}{cq}J_{k-1}\left(\frac{4\pi mn}{cq}\right),
\end{align}
with $M\ll q^{1/2+\varepsilon}$, $N\ll q^{1+\varepsilon}$. The functions $\mathcal{V}$ and $\mathcal{W}$ are supported in $[1,2]$ and satisfy the bound 
\begin{align*}
    \mathcal{V}^{(j)}(x), \ \mathcal{W}^{(j)}(x)\ll_{j} 1.
\end{align*}

We first separate the range $c\geq q$. Let
\begin{align*}
    \mathcal{O}=\mathcal{O}_{\geq}+\mathcal{O}_{<},
\end{align*}
where $\mathcal{O}_{\geq}$ and $\mathcal{O}_{<}$ denote the contribution of $c \geq q$ and $c<q$, respectively.

\begin{lemma}
We have 
  \begin{align}\label{large c}
      \mathcal{O}_{\geq}\ll q^{-3/4+\varepsilon}.
  \end{align}
\end{lemma}

\begin{proof}
By Weil's bound, we have
\begin{align*}
    S_{\chi}(m^2,n^2;cq)\ll \tau(cq)(cq)^{1/2}(m^2,n^2,cq)^{1/2}.
\end{align*}
Since $(m,q)=1$, we have $(m^2,n^2,cq)=(m^2,n^2,c)$.

Notice that $(m,n,c)=\sum_{d\mid (m,n,c)}\phi(d)$, we have
\begin{align*}
    \sum_{m\asymp M}\sum_{n\asymp N}(m^2,n^2,c)^{1/2}&\leq \sum_{m\asymp M}\sum_{n\asymp N}(m,n,c)\\
    &\leq \sum_{d\mid c}\phi(d)\sum_{\substack{m\asymp M\\d\mid m}}1\sum_{\substack{n\asymp N\\d\mid n}}1\ll MN\sum_{d\mid c}\frac{\phi(d)}{d^{2}}\ll MN c^{\varepsilon}.
\end{align*}
Thus we have  
\begin{align*}
\mathcal{O}_{\geq}&\ll (MN)^{-1/2}\sum_{n=1}^{\infty}\sum_{m=1}^{\infty}\mathcal{V}\left(\frac{n}{N}\right)\mathcal{W}\left(\frac{m}{M}\right)\sum_{c\geq q}\frac{\tau(cq)(cq)^{1/2}(m^2,n^2,c)^{1/2}}{cq}\left(\frac{mn}{cq}\right)^{k-1}\\
&\ll (MN)^{k-1/2}q^{-k+1/2+\varepsilon}\sum_{c\geq q}\frac{1}{c^{k-1/2-\varepsilon}}\ll (MN)^{k-1/2}q^{-2k+2+\varepsilon}.
\end{align*}
By $M\ll q^{1/2+\varepsilon}$, $N\ll q^{1+\varepsilon}$ and $k\geq 4$, the above is
\begin{align*}
    \ll q^{-k/2+5/4+\varepsilon}\ll q^{-3/4+\varepsilon}.
\end{align*}
\end{proof}

It remains to consider the range $c<q$. In particular, in this range, we have $(c,q)=1$. We further divide the $c$-sum into dyadic blocks $c\asymp C$, with $C<q$. Since $\chi(n)=0$ whenever $q\mid n$, we can remove the condition $(n,q)=1$. We apply Poisson summation formula to the $n$-sum with modulus $cq$ and get the $n$-sum is 
\begin{align}
    \frac{N}{cq}\sum_{h\in \mathbb{Z}}\sum_{a\mod cq}\overline{\chi(a)}S_{\chi}(m^2,a^2;cq)e\left(\frac{ah}{cq}\right)\times\int_{\mathbb{R}}\mathcal{V}(x)J_{k-1}\left(\frac{4\pi mNx}{cq}\right)e\left(-\frac{hNx}{cq}\right)dx.
\end{align}

Let
\begin{align*}
    \mathfrak{S}(m,h,cq)=\sum_{a\mod cq}\overline{\chi(a)}S_{\chi}(m^2,a^2;cq)e\left(\frac{ah}{cq}\right),
\end{align*}
and
\begin{align*}
    I_{m,c}(h)=\int_{\mathbb{R}}\mathcal{V}(x)J_{k-1}\left(\frac{4\pi mNx}{cq}\right)e\left(-\frac{hNx}{cq}\right)dx,
\end{align*}
we see that $I_{m,c}(h)$ is negligible unless
\begin{align}
    \left | 2m\pm h \right | \ll \frac{cq^{1+\varepsilon}}{N}.
\end{align}

Moreover, for $(m,h)$ pairs in this range we have
\begin{align}
 I_{m,c}(h)
\ll_k
\frac{\frac{mN}{cq}}
{\left(1+\frac{mN}{cq}\right)^{3/2}}. 
\end{align}

\section{Evaluation of the Complete Exponential Sum}\label{calculation of an exponential sum}
We now evaluate the complete exponential sum $\mathfrak S(m,h;cq)$.
Opening the Kloosterman sum, we see that
\begin{align*}
    \mathfrak{S}(m,h;cq)=\sum_{a\ (\mod cq)}\overline{\chi(a)}S_{\chi}(m^2,a^2;cq)e\left(\frac{ah}{cq}\right)=\sum_{a\ (\mod cq)}\overline{\chi(a)}\sum_{\substack{d \ (\mod cq)\\(d,cq)=1}}\chi(d)e\left(\frac{m^2d+a^2\bar{d}+ah}{cq}\right).
\end{align*}

Interchanging the order of summation, we obtain
\begin{align*}
    \sum_{\substack{d\ (\mod cq)\\ (d,cq)=1}}\chi(d)e\left(\frac{m^2d}{cq}\right)\sum_{a \ (\mod cq)}\overline{\chi(a)}e\left(\frac{a^2\bar{d}+ah}{cq}\right).
\end{align*}

Since $(d,cq)=1$, we can sum over $ad$ and get
\begin{align*}
    &\sum_{\substack{d\ (\mod cq)\\ (d,cq)=1}}\chi(d)e\left(\frac{m^2d}{cq}\right)\sum_{a \ (\mod cq)}\overline{\chi(ad)}e\left(\frac{a^2d+adh}{cq}\right)\\
    =&\sum_{a \ (\mod cq)}\overline{\chi(a)}\sum_{\substack{d\ (\mod cq)\\ (d,cq)=1}}e\left(\frac{d(m^2+a^2+ah)}{cq}\right)=\sum_{a \ (\mod cq)}\overline{\chi(a)}S(m^2+a^2+ah,0;cq).
\end{align*}

Although only the case $(c,q)=1$ is needed in the sequel, we first record a slightly more general factorization of the complete exponential sum. Let $cq=q^{A}c_0$, where $A=\nu_q(c)+1$ and $(c_0,q)=1$. Then by the Chinese remainder theorem and the multiplicativity of Ramanujan sums, we can write $a\ (\mod cq)$ as $a=a_qc_0\overline{c_0}+a_0q^{A}\overline{q^{A}}$, where $a_q \ (\mod q^A)$, $a_0 \ (\mod c_0)$, $c_0\overline{c_0}\equiv 1\ (\mod q^A)$ and $q^{A}\overline{q^{A}}\equiv 1 \ (\mod c_0)$. Then we have $\chi(a)=\chi(a_q)$, $a^2+ah+m^2\equiv a_q^2+a_qh+m^2\ (\mod q^A)$ and $a^2+ah+m^2\equiv a_0^2+a_0h+m^2 \ (\mod c_0)$. Thus by twisted multiplicativity of Ramanujan sums, we have
\begin{align*}
    &\sum_{a \ (\mod cq)}\overline{\chi(a)}S(m^2+a^2+ah,0;cq)\\
    &=\sum_{a_q \ (\mod q^A)}\sum_{a_0\ (\mod c_0)}\overline{\chi(a_q)}S(\overline{c_0}(m^2+a_q^2+a_qh),0;q^A)S(\overline{q^{A}}(m^2+a_0^2+a_0h),0;c_0)\\
    &=\sum_{a_q \ (\mod q^A)}\sum_{a_0\ (\mod c_0)}\overline{\chi(a_q)}S(m^2+a_q^2+a_qh,0;q^A)S(m^2+a_0^2+a_0h,0;c_0)\\
    &=\mathfrak{S}_{q}(m,h;q^{A})\mathfrak{S}_{c_0}(m,h;c_0),
\end{align*}
where $$\mathfrak{S}_{q}(m,h;q^{A}):=\sum_{a_q \ (\mod q^A)}\overline{\chi(a_q)}S(m^2+a_q^2+a_qh,0;q^A)$$
and
$$\mathfrak{S}_{c_0}(m,h;c_0):=\sum_{a_0\ (\mod c_0)}S(m^2+a_0^2+a_0h,0;c_0).$$
The $c_0$-part is evaluated as in \cite[Ch. 8]{IM2001}. For completeness, we include the calculation. Opening the Ramanujan sum, we have
\begin{align*}
    \mathfrak{S}_{c_0}(m,h;c_0)&=\sum_{a_0\ (\mod c_0)}\sum_{\substack{d \mid c_0\\ d\mid m^2+a_0^2+a_0h}}\mu(c_0/d)d\\
    &=\sum_{d\mid c_0}d\mu(c_0/d)\sum_{\substack{a_0\ (\mod c_0)\\  m^2+a_0^2+a_0h\equiv 0\ (\mod d)}}1=c_0\sum_{d\mid c_0}\mu(c_0/d)\nu_{d}(h^2-4m^2),
\end{align*}
where $\nu_{d}(h^2-4m^2)$ is the number of solutions to the congruence 
$$
m^2+a_0^2+a_0h\equiv 0\ (\mod d)
$$ 
in $a_0 \ (\mod d)$ which is also equal to half the number of solutions to the congruence 
$$
x^2\equiv D \ (\mod 4d)
$$
in $x\ (\mod 4d)$ with $D=h^2-4m^2$.
Let 
$$
G(D;c_0)=\sum_{d\mid c_0}\mu(c_0/d)\nu_{d}(D),
$$
then 
\begin{equation}
    \mathfrak{S}_{c_0}(m,h;c_0)=c_0G(D;c_0)
\end{equation}

Now we deal with $\mathfrak{S}_{q}(m,h;q^{A})$. Similarly, we open the Ramanujan sum and arrive at
\begin{align*}
    \mathfrak{S}_{q}(m,h;q^{A})=\sum_{a_{q}\ (\mod q^A)}\overline{\chi(a_{q})}\sum_{\substack{d\mid q^{A}\\d\mid a_q^2+ha_q+m^2}}d\mu(q^A/d)=\sum_{\beta=0}^{A}q^{\beta}\mu(q^{A-\beta})\sum_{\substack{a_q\ (\mod q^A)\\a_{q}^2+ha_q+m^2\equiv 0 \ (\mod q^{\beta})}}\overline{\chi(a_{q})}.
\end{align*}
Since $\mu(q^{A-\beta})=0$ unless $A-\beta\in\{0,1\}$, only the terms $\beta=A$ and $\beta=A-1$ can contribute. Thus 
\begin{align*}
    \mathfrak{S}_{q}(m,h;q^{A})=q^{A}\sum_{\substack{a_q\ (\mod q^A)\\a_{q}^2+ha_q+m^2\equiv 0 \ (\mod q^{A})}}\overline{\chi(a_{q})}-q^{A-1}\sum_{\substack{a_q\ (\mod q^A)\\a_{q}^2+ha_q+m^2\equiv 0 \ (\mod q^{A-1})}}\overline{\chi(a_{q})}
\end{align*}

We now return to the range relevant to our application. Since $c<q$, we have $(c,q)=1$, and hence $A=1$ and $c_0=c$. The term $\beta=0$ vanishes since $\chi$ is non-principal. Hence
\begin{align*}
    \mathfrak{S}_{q}(m,h;q)=q\sum_{\substack{a_q\ (\mod q)\\a_{q}^2+ha_q+m^2\equiv 0 \ (\mod q)}}\overline{\chi(a_{q})}.
\end{align*}

\begin{lemma}\label{explicit of S}
   Assume $(m,q)=1$, we have 
    \begin{equation}\label{q nmid m}
        \mathfrak{S}_{q}(m,h;q)=q\chi(-1)(\chi(h+2m)+\chi(h-2m)).
    \end{equation}
\end{lemma}
\begin{proof}
    Let $D=h^2-4m^2$. Consider the congruence
    \begin{equation}\label{aq mod q}
        a_{q}^2+ha_q+m^2\equiv 0 \ (\mod q).
    \end{equation}

\textbf{case I:} If $\left(\frac{D}{q}\right)=-1$, then there is no solution and $\mathfrak{S}_{q}(m,h;q)=0$.
    Notice that in this case we have 
    \begin{align*}
       \chi(h+2m)\chi(h-2m)=\chi(D)=-1 
    \end{align*}
    and $\chi$ is real, thus one of $\chi(h+2m),\chi(h-2m)$ is $1$ and the other is $-1$. Hence the right-hand side of \eqref{q nmid m} is also zero.

\textbf{case II:} If $\left(\frac{D}{q}\right)=1$ and $D\not\equiv 0\ (\mod q)$, we assume that $D\equiv s^2\ (\mod q)$. The congruence \eqref{aq mod q} has two solutions $a_1=\frac{s-h}{2}$ and $a_2=\frac{-s-h}{2}$. Together with $q\nmid m$, we get $\chi(a_1)\chi(a_2)=\chi(m^2)=1$, which implies neither $a_1$ nor $a_2$ is zero modulo $q$ and $\chi(a_1)=\chi(a_2)$.

Notice that 
$$
(a_1+m)^2+(h-2m)a_1\equiv a_1^2+a_1h+m^2\equiv 0\ (\mod q).
$$
Moreover, $D\not\equiv0\pmod q$ implies
$a_1+m\not\equiv0\pmod q$. Indeed, if $a_1\equiv-m\pmod q$, then the congruence
\eqref{aq mod q}, together with $q\nmid m$, would give
$h\equiv2m\pmod q$, and hence $D\equiv0\pmod q$.
Therefore, we have 
$$
1=\chi((a_1+m)^2)=\chi(-(h-2m)a_1)=\chi(-1)\chi(h-2m)\chi(a_1),
$$
thus $\chi(a_1)=\chi(-1)\chi(h-2m)$.
Moreover, $\chi(h+2m)\chi(h-2m)=\chi(D)=1$ implies $\chi(h+2m)=\chi(h-2m)$. Therefore
\begin{align*}
\chi(a_1)+\chi(a_2)=\chi(-1)
\bigl(\chi(h+2m)+\chi(h-2m)\bigr),
\end{align*}
which proves \eqref{q nmid m} in this case.

\textbf{case III:} If $D\equiv 0\ (\mod q)$, \eqref{aq mod q} becomes $(2a_q+h)^2\equiv 0 \ (\mod q )$, which has a double root $a=-\frac{h}{2}$. The left hand side is $q\chi(-\frac{h}{2})$. On the other hand, since $q\nmid m$, the two factors $h+2m$ and $h-2m$ cannot both
vanish modulo $q$. Without loss of generality, we assume $q\mid h+2m$, then $h-2m\equiv-4m\pmod q$. The right hand side becomes $q\chi(-1)(0+\chi(h-2m))=q\chi(-1)\chi(-4m)=q\chi(m)=q\chi(-\frac{h}{2})$, which yields \eqref{q nmid m}.
\end{proof}

For completeness, we also record the complementary case $q\mid m$, although it is not needed in our application.
\begin{lemma}
    Assume $q\mid m$, we have
    \begin{equation}\label{q mid m}
        \mathfrak{S}_{q}(m,h;q)=q\chi(-h).
    \end{equation}
\end{lemma}
\begin{proof}
    Since $q \mid m$, \eqref{aq mod q} becomes
    \begin{align*}
        a_q(a_q+h)\equiv 0\ (\mod q).
    \end{align*}
Its solutions are contained in $\{0,-h\}$. Since $\chi(0)=0$, the corresponding character sum is $\chi(-h)$. Thus $\mathfrak{S}_{q}(m,h;q)=q\chi(-h)$.
\end{proof}
Combining the evaluations of the $q$-part and the $c$-part, in the
range relevant to our application we obtain
\begin{equation}\label{explicit-complete-sum}
\mathfrak S(m,h;cq)
=
cq\,\chi(-1)
\bigl(
\chi(h-2m)+\chi(h+2m)
\bigr)
G(h^2-4m^2;c).
\end{equation}

\section{The singular contribution}\label{The singular contribution}
In this section, we deal with the singular contribution of $h=\pm 2m$. In this case we have $D=h^2-4m^2=0$. Thus we need to estimate
\begin{align*}
\mathcal O_{\rm sing}(M,N,C)
=
\frac1{\sqrt{MN}}
\sum_{m\asymp M}
\sum_{\substack{c\asymp C\\(c,q)=1}}
\frac{N}{cq}
\Big\{
&\chi(-1)\chi(4m)G(0;c)I_{m,c}(2m)
\\
+{}&
\chi(-1)\chi(-4m)G(0;c)I_{m,c}(-2m)
\Big\}.
\end{align*}

We will need the following proposition.
\begin{proposition}\cite[Proposition~8.1]{IM2001}\label{prop:8.1}
Let $D\equiv0,1\pmod4$ and $c\ge1$. Let $G(D;c)$ be as defined above. Factoring uniquely $c$ into $sr$, where $s$ is squarefree, $4r$ is squareful and $(s,2r)=1$, we have
\[
G(D;c)=G(D;s)G(D;r)=\left(\frac{D}{s}\right)G(D;r).
\]
Moreover, taking \(D=0\) in the local formulas
\cite[(8.5)--(8.6)]{IM2001}, we obtain
\begin{align*}
G(0;p^\gamma)
=
\begin{cases}
0, & \gamma \text{ is odd},\\
\phi\left(p^{\gamma/2}\right), & \gamma \text{ is even},
\end{cases}
\end{align*}
for every prime $p$ and every $\gamma\geq1$. Therefore, by multiplicativity,
\begin{align*}
G(0;c)
=
\begin{cases}
\phi(r), & c=r^2,\\[2mm]
0, & c \text{ is not a square}.
\end{cases}
\end{align*}
\end{proposition}

It follows that
\begin{align*}
    \sum_{c\asymp C}\frac{\left|G(0;c)\right|}{c}=\sum_{r^2\asymp C}\frac{\phi(r)}{r^2}\ll \sum_{C^{1/2}\leq r<2C^{1/2}}\frac{1}{r}\ll 1.
\end{align*}

On the other hand, 
\begin{align*}
I_{m,c}(\pm2m)=&\int_{\mathbb{R}}\mathcal{V}(x)J_{k-1}\left(\frac{4\pi mNx}{cq}\right)e\left(-\frac{\pm2mNx}{cq}\right)dx
\ll_k \frac{\frac{mN}{cq}}{(1+\frac{mN}{cq})^{3/2}}\ll_k 1.
\end{align*}

Thus we have
\begin{align}\label{O sing}
    \mathcal O_{\rm sing}(M,N,C)&\ll \frac{1}{\sqrt{MN}} \sum_{m\asymp M} \sum_{\substack{c\asymp C\\ (c,q)=1}}\frac{N}{cq}\left|G(0;c)\right|\times \big(\left|I_{m,c}(2m)\right|+\left|I_{m,c}(-2m)\right|\big)\\ \nonumber
    &\ll \frac{(MN)^{1/2}}{q}\ll q^{-1/4+\varepsilon}. 
\end{align}

Next we assume $D\ne 0$, i.e. $h\ne \pm 2m$.

\section{The Large-$N$ Range}\label{largeN}
We now turn to the large-$N$ range.
\subsection{Separation of Variables}
Denote 
\begin{align}\label{off diagonal after ayadic}
   \mathcal{O}(M,N,C)=N^{1/2}M^{-1/2}\sum_{\substack{m\geq 1\\(m,q)=1}}\mathcal{W}\left(\frac{m}{M}\right)\sum_{c \asymp C}\frac{1}{(cq)^2}\sum_{\substack{h\in \mathbb{Z}\\ h\ne \pm 2m}}\mathfrak{S}(m,h;cq)\times I_{m,c}(h). 
\end{align}
By \eqref{explicit-complete-sum}, we have
\begin{align*}
  \mathfrak{S}(m,h;cq)=cq\chi(-1)(\chi(h-2m)+\chi(h+2m))G(D;c).  
\end{align*}

We factor $D=(h-2m)(h+2m)=ab$ as in \cite{IM2001}, with $a\equiv b \ (\mod 4)$. Making the change of variables $h=\frac{1}{2}(a+b)$, $m=\frac{1}{4}(b-a)$, $y=\frac{Nx}{cq}$ and still writing $y$ as $x$, we have
\begin{align*}
 \mathcal{O}(M,N,C)=\chi(-1)N^{-1/2}M^{-1/2}\sum_{c \asymp C}\sum_{\substack{D\equiv0,1\ (\mod 4)\\D\ne 0}}G(D;c)\sum_{\substack{ab=D\\ a\equiv b\ (\mod 4)}}(\chi(a)+\chi(b))I(a,b,c),
\end{align*}
where
\begin{align*}
    I(a,b,c)=\mathcal{W}\left(\frac{b-a}{4M}\right)\int_{\mathbb{R}}\mathcal{V}\left(\frac{cqx}{N}\right)J_{k-1}\left(\pi (b-a)x\right)e\left(-\frac{(a+b)x}{2}\right)dx.
\end{align*}
Then we separate the variables $a$ and $b$ by Fourier transform. Using the decomposition of the Bessel function given in Lemma \ref{besselfunction}, we get
\begin{align*}
    I(a,b,c)&=\mathcal{W}\left(\frac{b-a}{4M}\right)\int_{\mathbb{R}}\mathcal{V}\left(\frac{cqx}{N}\right)W\left(\pi (b-a)x\right)e\left(-ax\right)dx\\
     &+\mathcal{W}\left(\frac{b-a}{4M}\right)\int_{\mathbb{R}}\mathcal{V}\left(\frac{cqx}{N}\right)\overline{W\left(\pi (b-a)x\right)}e\left(-bx\right)dx\\
    &=I^{+}(a,b,c)+I^{-}(a,b,c).
\end{align*}
Accordingly, we can decompose $\mathcal{O}(M,N,C)=\mathcal{O}^{+}(M,N,C)+\mathcal{O}^{-}(M,N,C)$ and we will treat $\mathcal{O}^{+}(M,N,C)$, the other is similar. Notice that $\pi(b-a)x\asymp \frac{MN}{Cq}$, repeated integration by parts yields the following bound for $I^{+}(a,b,c)$.
\begin{lemma}
    We have
    \begin{align*}
        I^{+}(a,b,c)\ll \frac{N}{Cq}\frac{\frac{MN}{Cq}}{(1+\frac{MN}{Cq})^{3/2}}\left(1+\frac{\left|a\right|N}{Cq}\right)^{-\alpha}
    \end{align*}
    for any $\alpha\geq 0$, where the implied constant depends only on $\alpha$.
\end{lemma}

Now we split $a, b$ sum into dyadic ranges and assume that
\begin{align*}
    \left|a\right| \asymp A, \ \left|b\right| \asymp B
\end{align*}
and 
\begin{align}\label{upper bound of A B}
    A\ll \frac{Cq^{1+\varepsilon}}{N},\ B\ll \left(M+\frac{Cq}{N}\right)q^{\varepsilon}.
\end{align}
We denote by $\mathcal{O}^{+}(A,B,M,N,C)$ the corresponding portion of $\mathcal{O}^{+}(M,N,C)$, accordingly.
Let 
\begin{align*}
    F_{x}(z)=\mathcal{W}\left(\frac{z}{4M}\right)W\left(\pi zx\right).
\end{align*}

We have 
\begin{align*}
    \widehat{F_{x}}(t)=\int_{\mathbb{R}}F_{x}(z)e\left(-tz\right)dz,
\end{align*}
and 
\begin{align*}
        F_{x}(z)=\int_{\mathbb{R}}\widehat{F_{x}}(t)e\left(tz\right)dt.
\end{align*}
Thus 
\begin{align*}
    F_{x}(b-a)e\left(-ax\right)=\int_{\mathbb{R}}\widehat{F_{x}}(t)e\left(t(b-a)\right)e(-ax)dt=\int_{\mathbb{R}}\widehat{F_{x}}(t)e\left(-(t+x)a\right)e(tb)dt.
\end{align*}
We have
\begin{align*}
    F_x^{(j)}(z)\ll_{j} M^{-j}\frac{Mx}{(1+Mx)^{3/2}},
\end{align*}
for any $j\geq 0$, which yields
\begin{align*}
    \left|\widehat{F_{x}}(t)\right|\ll M \frac{Mx}{(1+Mx)^{3/2}},
\end{align*}
and integration by parts twice shows that
\begin{align*}
    \left|\widehat{F_{x}}(t)\right|\ll M \frac{Mx}{(1+Mx)^{3/2}}\left(1+M\left|t\right|\right)^{-2}.
\end{align*}
Thus 
\begin{align*}
    \int_{\mathbb{R}}\left|\widehat{F_{x}}(t)\right|dt\ll M \frac{Mx}{(1+Mx)^{3/2}}\int_{\mathbb{R}}\left(1+M\left|t\right|\right)^{-2}dt\ll \frac{Mx}{(1+Mx)^{3/2}}.
\end{align*}
Recall that $x\asymp \frac{N}{cq}$, the above is 
\begin{align*}
    \ll \frac{\frac{NM}{Cq}}{(1+\frac{MN}{Cq})^{3/2}}.
\end{align*}

Then we see that the $\chi(a)$-part of $\mathcal{O}^{+}(A,B,M,N,C)$ is 
\begin{align*}
\chi(-1)&N^{-1/2}M^{-1/2}\int_{\mathbb{R}}\int_{\mathbb{R}}\widehat{F_{x}}(t)\sum_{c\asymp C}\mathcal{V}\left(\frac{cqx}{N}\right)\sum_{D\equiv0,1\ (\mod 4)}G(D;c)\underset{ab=D, a\equiv b\ (\mod 4)}{\sum_{a\asymp A}\sum_{b\asymp B}}\chi(a)e(-(t+x)a)e(tb)dtdx\\ 
    &\ll N^{-1/2}M^{-1/2}\times\frac{N}{Cq}\times\frac{\frac{NM}{Cq}}{(1+\frac{MN}{Cq})^{3/2}}\\
    &\times\sup_{x,t}\sum_{c\asymp C}\left|\sum_{D\equiv0,1\ (\mod 4)}G(D;c)\underset{ab=D, a\equiv b\ (\mod 4)}{\sum_{a\asymp A}\sum_{b\asymp B}}\chi(a)e(-(t+x)a)e(tb)\right|.
\end{align*}

\subsection{The Iwaniec--Michel Estimate}
We will use the following quadratic bilinear estimate of
Iwaniec and Michel.
\begin{proposition}\label{IMest}\cite[Proposition 10.1]{IM2001}
Let $A,B,C\geq 1$, and let $\{x_a\}_{a\geq 1}$ and $\{y_b\}_{b\geq 1}$ be sequences of complex numbers of modulus bounded by one.
 Then
\begin{align*}
\sum_{c\asymp C}
\left|
\sum_{D\equiv0,1\ (\mod 4)} G(D;c)
\sum_{\substack{ab=D\\ a\asymp A,\ b\asymp B}}
x_a y_b
\right|
\ll_\varepsilon
(ABC)^\varepsilon
(AB)^{1/2}(A+C)^{1/2}(B+C)^{1/2}  
\end{align*}
for any $\varepsilon>0$, the implied constant depending on $\varepsilon$.
\end{proposition}

We replace the congruence $a\equiv b\ (\mod 4)$ by $1_{a\equiv b\ (\mod 4)}=\frac{1}{4}\sum_{l\ (\mod 4)}e\left(\frac{l(a-b)}{4}\right)$. Let $x_a=\chi(a)e(-(t+x)a)e(\frac{al}{4})$ and $y_b=e(tb)e(\frac{-lb}{4})$ then $\left|x_a\right|,\left|y_b\right|\leq 1$. For each fixed $x$, $t$ and $l$, Proposition \ref{IMest} applies uniformly, since the resulting coefficients have modulus at most one. Therefore,
\begin{align*}
    \frac{1}{4}\sum_{l\ (\mod 4)}\sum_{c\asymp C}\left|\sum_{D\equiv0,1\ (\mod 4)}G(D;c)\underset{ab=D}{\sum_{a\asymp A}\sum_{b\asymp B}}x_ay_b\right|\ll (ABC)^{\varepsilon}(AB)^{1/2}(A+C)^{1/2}(B+C)^{1/2}.
\end{align*}
Together with \eqref{upper bound of A B}, we can get the $\chi(a)$-part of $\mathcal{O}^{+}(A,B,M,N,C)$ is 
\begin{align*}
    \ll& N^{-1/2}M^{-1/2}\times\frac{N}{Cq}\times\frac{\frac{NM}{Cq}}{(1+\frac{MN}{Cq})^{3/2}}\times(ABC)^{\varepsilon}(AB)^{1/2}(A+C)^{1/2}(B+C)^{1/2}\\ 
    &\ll\frac{q^{\varepsilon}}{(MN)^{1/2}}\frac{\frac{NM}{Cq}}{(1+\frac{MN}{Cq})^{3/2}}\times\left(M+\frac{Cq}{N}\right)
    \ll q^{\varepsilon}\frac{M^{1/2}}{N^{1/2}}\left(1+\frac{MN}{Cq}\right)^{-1/2}.
\end{align*}
Here we use $A+C\ll \frac{Cq^{1+\varepsilon}}{N}$ and $B+C\ll M+\frac{Cq^{1+\varepsilon}}{N}$. The $\chi(b)$-part is treated in the same way, with the character
incorporated into the $b$-sequence. The contribution
$\mathcal{O}^{-}(A,B,M,N,C)$ is handled similarly. Therefore,
\begin{equation*}
    \mathcal{O}^{\pm}(A,B,M,N,C)\ll q^{\varepsilon}\frac{M^{1/2}}{N^{1/2}}\left(1+\frac{MN}{Cq}\right)^{-1/2}\ll q^{1/4+\varepsilon}N^{-1/2}.
\end{equation*}
Summing over the $O(q^\varepsilon)$ admissible dyadic ranges $A$ and $B$, we conclude that
\begin{equation}\label{bound of large N}
    \mathcal{O}(M,N,C)\ll q^{1/4+\varepsilon}N^{-1/2}.
\end{equation}
Hence, if $N\geq q^{1/2+\delta}$ for some fixed $\delta>0$, then $\mathcal O(M,N,C)
\ll q^{-\delta/2+\varepsilon}$, which gives a power saving.

\section{The Small-$N$ Range}\label{smallN}
We now turn to the complementary small-$N$ range, where the dual $h$-sum is longer and the bilinear estimate is insufficient. By \eqref{off diagonal after ayadic}, we need to deal with
\begin{align*}  N^{1/2}M^{-1/2}\sum_{\substack{m\geq 1\\(m,q)=1}}\mathcal{W}\left(\frac{m}{M}\right)\sum_{c\asymp C}\frac{1}{cq}\sum_{\substack{h\in \mathbb{Z}\\h\ne \pm 2m}}\chi(-1)(\chi(h-2m)+\chi(h+2m))G(h^2-4m^2;c)I_{m,c}(h).
\end{align*}
By the decomposition of the Bessel function given in
Lemma \ref{besselfunction}, we write $I_{m,c}(h)=I^{+}_{m,c}(h)+I^{-}_{m,c}(h)$. Next we consider the $I^{+}_{m,c}(h)$ part and the $I^{-}_{m,c}(h)$-part is analogous. Repeated integration by parts shows that $I^{+}_{m,c}(h)$ is negligible unless
\begin{align}\label{effective range of h}
    \left|h-2m\right|\ll \frac{Cq^{1+\varepsilon}}{N}.
\end{align}

Consider $G(h^2-4m^2;c)=\sum_{d\mid c}\mu(c/d)\nu_{d}(h^2-4m^2)$, by definition, $\nu_{d}(h^2-4m^2)$ is equal to half the number of solutions to the congruence
\begin{align*}
    x^2\equiv h^2-4m^2\ (\mod 4d).
\end{align*}
Thus if $h\equiv r \ (\mod 4c)$, then for any $d\mid c$, $h\equiv r \ (\mod 4d)$, thus 
\begin{align}
    G(h^2-4m^2;c)=G(r^2-4m^2;c).
\end{align}
Let $h=\rho+4ct$, where $\rho \ (\mod 4c)$. Then $\chi(h\pm2m)=\chi(\rho\pm 2m+4ct)$. Recalling that $(4c,q)=1$ and $\chi$ is modulo $q$, we get \begin{equation}
    \chi(\rho\pm 2m+4ct)=\chi(4c)\chi(t+\alpha_{\pm}),
\end{equation}
where $\alpha_{\pm}\equiv (4c)^{-1}(\rho\pm 2m)\ (\mod q)$.

On the other hand, \eqref{effective range of h} becomes
\begin{align*}
    \left|t+\frac{\rho-2m}{4c}\right|\ll \frac{q^{1+\varepsilon}}{N}.
\end{align*}
Thus the length of the effective $t$-range is $\ll \frac{q^{1+\varepsilon}}{N}$, independently of $c$. And the integral part becomes
\begin{align*}
&\int_{\mathbb{R}}\mathcal{V}\left(x\right)W\left(\frac{4\pi mNx}{cq}\right)e\left(-\frac{(h-2m)Nx}{cq}\right)dx\\
&=\int_{\mathbb{R}}\mathcal{V}\left(x\right)W\left(\frac{4\pi mNx}{cq}\right)e\left(-\frac{(\rho-2m)Nx}{cq}\right)e\left(-\frac{4tNx}{q}\right)dx,
\end{align*}
which we denote by $\omega^{+}_{m,c,\rho}(t)$. Then repeated integration by parts yields
\begin{lemma}
    We have
    \begin{equation}\label{upper bound of omega}
        \frac{d^j}{dt^j}{\omega^{+}_{m,c,\rho}(t)}\ll_{j,A} \frac{\frac{MN}{cq}}{(1+\frac{MN}{cq})^{3/2}}\left(\frac{N}{q}\right)^{j}\left(1+\frac{N}{q}\left|t+\frac{\rho-2m}{4c}\right|\right)^{-A}.
    \end{equation}
\end{lemma}

Hence we arrive at
\begin{align}\label{after valuable change}
&N^{1/2}M^{-1/2}\sum_{\substack{m\geq 1\\(m,q)=1}}\mathcal{W}\left(\frac{m}{M}\right)\sum_{c\asymp C}\frac{\chi(-1)\chi(4c)}{cq}\\ \nonumber
&\sum_{\rho \ (\mod 4c)}G(\rho^2-4m^2;c)\sum_{\substack{\left|t+\frac{\rho-2m}{4c}\right|\ll \frac{q^{1+\varepsilon}}{N}\\\rho+4ct\ne \pm 2m}}(\chi(t+\alpha_{+})+\chi(t+\alpha_{-}))\omega^{+}_{m,c,\rho}(t).
\end{align}
The exclusion $\rho+4ct\neq\pm2m$ removes at most two values of $t$. Thus the remaining set is a union of $O(1)$ intervals, and the same Burgess estimate applies to each of them. In what follows, we suppress this exclusion from the notation; all the displayed $t$-sums are understood as sums over the resulting $O(1)$ intervals.

\subsection{$t$-sum}

For the $t$-sum, partial summation gives
\begin{align*}
&
\left|
\sum_{\left|t+\frac{\rho-2m}{4c}\right|
\ll \frac{q^{1+\varepsilon}}{N}}
\chi(t+\alpha_\pm)\omega^+_{m,c,\rho}(t)
\right|
\\
&\ll
\sup_{u}
\left|
\sum_{\substack{
\left|t+\frac{\rho-2m}{4c}\right|
\ll \frac{q^{1+\varepsilon}}{N}\\
t\leq u}}
\chi(t+\alpha_\pm)
\right|
\left(
\sup_{t\in\mathbb R}
|\omega^+_{m,c,\rho}(t)|
+
\int_{\mathbb R}
|{\omega^+_{m,c,\rho}}'(t)|\,dt
\right).
\end{align*}
Here the supremum is taken over the endpoints of the partial sums in
the effective range. Every such partial sum is an incomplete character
sum over an interval of length $\ll \frac{q^{1+\varepsilon}}{N}$.
Hence, by the Burgess bound,
\[
\sup_{u}
\left|
\sum_{\substack{
\left|t+\frac{\rho-2m}{4c}\right|
\ll \frac{q^{1+\varepsilon}}{N}\\
t\leq u}}
\chi(t+\alpha_\pm)
\right|
\ll_\varepsilon
\left(\frac{q^{1+\varepsilon}}{N}\right)^{1/2}
q^{3/16+\varepsilon}.
\]

On the other hand, by \eqref{upper bound of omega},
\begin{align*}
\sup_{t\in\mathbb R}
|\omega^+_{m,c,\rho}(t)|
\ll
\frac{\frac{MN}{cq}}
     {\left(1+\frac{MN}{cq}\right)^{3/2}},
\end{align*}
and
\begin{align*}
\int_{\mathbb R}
|{\omega^+_{m,c,\rho}}'(t)|\,dt
&\ll
\frac{\frac{MN}{cq}}
     {\left(1+\frac{MN}{cq}\right)^{3/2}}
\frac{N}{q}
\int_{\mathbb R}
\left(
1+\frac{N}{q}
\left|t+\frac{\rho-2m}{4c}\right|
\right)^{-A}dt
\\
&\ll
\frac{\frac{MN}{cq}}
     {\left(1+\frac{MN}{cq}\right)^{3/2}}.
\end{align*}
Therefore
\[
\sum_{\left|t+\frac{\rho-2m}{4c}\right|
\ll \frac{q^{1+\varepsilon}}{N}}
\chi(t+\alpha_\pm)\omega^+_{m,c,\rho}(t)
\ll_\varepsilon
\left(\frac{q^{1+\varepsilon}}{N}\right)^{1/2}
q^{3/16+\varepsilon}
\frac{\frac{MN}{cq}}
     {\left(1+\frac{MN}{cq}\right)^{3/2}}.
\]
Since $c\asymp C$, applying the same estimate to both signs gives
\begin{align}\label{upper bound of t sum}
&
\sum_{\left|t+\frac{\rho-2m}{4c}\right|
\ll \frac{q^{1+\varepsilon}}{N}}
\bigl(\chi(t+\alpha_+)+\chi(t+\alpha_-)\bigr)
\omega^+_{m,c,\rho}(t)
\nonumber\\
&\qquad\ll_\varepsilon
\left(\frac{q^{1+\varepsilon}}{N}\right)^{1/2}
q^{3/16+\varepsilon}
\frac{\frac{MN}{Cq}}
     {\left(1+\frac{MN}{Cq}\right)^{3/2}}.
\end{align}
\subsection{$\rho$-sum}

For the $\rho$-sum, we have the following upper bound.
\begin{lemma}
   We have
   \begin{equation}\label{upper bound of rho}
       \sum_{\rho\ (\mod 4c)}\left|G(\rho^2-4m^2;c)\right|\ll_{\varepsilon} c^{1+\varepsilon}.
   \end{equation}
\end{lemma}
\begin{proof}
    By the definition of $G(\rho^2-4m^2;c)$, we get the left hand side is 
    \begin{align*}
        \leq &\sum_{\rho \ (\mod 4c)}\sum_{b\mid c}\nu_{b}(\rho^2-4m^2)=\sum_{\rho \ (\mod 4c)}\sum_{b\mid c}\sum_{\substack{r\ (\mod b)\\r^2+r\rho+m^2\equiv 0\ (\mod b)}}1\\
        &\leq \sum_{b\mid c}\sum_{r\ (\mod b)}\sum_{\substack{\rho\ (\mod 4c)\\r\rho\equiv -r^2-m^2\ (\mod b)}}1\leq \sum_{b\mid c}\sum_{r\ (\mod b)}\frac{4c}{b}(b,r)\leq \sum_{b\mid c}\frac{4c}{b}\sum_{d\mid b}d\sum_{\substack{r\ (\mod \frac{b}{d})\\(r,\frac{b}{d})=1}}1\\
        &\leq 4c\sum_{b\mid c}\tau(b)\leq 4c\tau(c)^2\ll c^{1+\varepsilon}.
    \end{align*}
\end{proof}

Together with \eqref{upper bound of t sum} and \eqref{upper bound of rho}, we see that \eqref{after valuable change} is 
\begin{align*}
    \ll &N^{1/2}M^{-1/2}\sum_{\substack{m\geq 1\\(m,q)=1}}\mathcal{W}\left(\frac{m}{M}\right)\sum_{c\asymp C}\frac{1}{cq}\times c^{1+\varepsilon}\times \left(\frac{q^{1+\varepsilon}}{N}\right)^{1/2}q^{\frac{3}{16}+\varepsilon}\times\frac{\frac{MN}{Cq}}{(1+\frac{MN}{Cq})^{3/2}}\\ \nonumber
    &\ll CM^{1/2}q^{-5/16+\varepsilon}\frac{\frac{MN}{Cq}}{(1+\frac{MN}{Cq})^{3/2}}.
\end{align*}

Consequently, since $M\ll q^{1/2+\varepsilon}$,
\begin{equation}\label{upper bound for small N}
\mathcal O(M,N,C)
\ll_\varepsilon
Nq^{-9/16+\varepsilon}.
\end{equation}

\section{Optimization of the Parameters}\label{Optimization of the Parameters}

We now combine the estimates obtained in the large-$N$ and small-$N$ ranges. From \eqref{bound of large N},
\begin{align*}
    \mathcal O(M,N,C)
    \ll q^{1/4+\varepsilon}N^{-1/2},
\end{align*}
whereas \eqref{upper bound for small N} gives
\begin{align*}
    \mathcal O(M,N,C)
    \ll Nq^{-9/16+\varepsilon}.
\end{align*}
Balancing the two bounds yields $N=q^{13/24}$.
Hence we use the small-$N$ estimate for $N\leq q^{13/24}$ and the
large-$N$ estimate for $N\geq q^{13/24}$. In either range,
\begin{align*}
    \mathcal O(M,N,C)\ll q^{-1/48+\varepsilon}.
\end{align*}

Summing over the dyadic blocks and combining
the resulting estimate with \eqref{upper bound of S2},
\eqref{diag-final}, and the estimates for the
large-modulus range and the singular frequencies,
we complete the proof of Theorem \ref{main thm}.

\section{a lower bound of the main term}\label{a lower bound of the main term}

In this section, we prove Proposition~\ref{prop:main-term-lower-bound}.

Recall that
\begin{align*}
\Lambda(s,\chi)
=
\left(\frac q\pi\right)^{(s+\nu)/2}
\Gamma\left(\frac{s+\nu}{2}\right)L(s,\chi),
\qquad
\nu=\frac{1-\chi(-1)}2
\end{align*}
satisfies the functional equation
\[
\Lambda(s,\chi)=\Lambda(1-s,\chi).
\]
Since $\chi$ is non-principal, Dirichlet's non-vanishing theorem gives $L(1,\chi)\neq0$. Moreover, since $\chi$ is real and its Euler product is positive for $s>1$, we have
\[
L(1,\chi)>0.
\]

Taking the logarithmic derivative at $s=1$, we have
\[
\frac{L'}{L}(1,\chi)
=
\frac{\Lambda'}{\Lambda}(1,\chi)
-
\frac12\log\frac q\pi
-
\frac12\psi\left(\frac{1+\nu}{2}\right),
\]
where $\psi=\Gamma'/\Gamma$. Differentiating once more gives
\begin{align*}
\left(\frac{\Lambda'}{\Lambda}\right)'(1,\chi)
=
\frac14\psi'\left(\frac{1+\nu}{2}\right)
+
\left(\frac{L'}{L}\right)'(1,\chi).
\end{align*}
Using
\begin{align*}
\left(\frac{\Lambda'}{\Lambda}\right)'
=
\frac{\Lambda''}{\Lambda}
-
\left(\frac{\Lambda'}{\Lambda}\right)^2,\qquad
\left(\frac{L'}{L}\right)'
=
\frac{L''}{L}
-
\left(\frac{L'}{L}\right)^2,
\end{align*}
we obtain
\[
\begin{aligned}
\frac{L''}{L}(1,\chi)
={}&
\frac{\Lambda''}{\Lambda}(1,\chi)
-
2\left(
\frac12\log\frac q\pi
+
\frac12\psi\left(\frac{1+\nu}{2}\right)
\right)
\frac{\Lambda'}{\Lambda}(1,\chi)
\\
&+
\left(
\frac12\log\frac q\pi
+
\frac12\psi\left(\frac{1+\nu}{2}\right)
\right)^2
-
\frac14\psi'\left(\frac{1+\nu}{2}\right).
\end{aligned}
\]

It follows from the definition of $\mathcal P_k(q,\chi)$ that
\begin{equation}\label{eq:main-lower-identity}
\begin{aligned}
&
\frac{\mathcal P_k(q,\chi)}{L(1,\chi)}
=
\frac{\Lambda''}{\Lambda}(1,\chi)+
\left[
\frac12\log q+a_k+b_k+\log\pi
-\psi\left(\frac{1+\nu}{2}\right)
\right]
\frac{\Lambda'}{\Lambda}(1,\chi)
\\
&\quad+
\left[
\frac12\log q+a_k+\frac12\log\pi
-\frac12\psi\left(\frac{1+\nu}{2}\right)
\right]
\times
\left[
b_k+\frac12\log\pi
-\frac12\psi\left(\frac{1+\nu}{2}\right)
\right]
-\frac14\psi'\left(\frac{1+\nu}{2}\right).
\end{aligned}
\end{equation}

Since $k$ is fixed, we have
\begin{equation}\label{eq:coefficient-lower}
\frac12\log q+a_k+b_k+\log\pi
-\psi\left(\frac{1+\nu}{2}\right)
=
\frac12\log q+O_k(1),
\end{equation}
and
\begin{equation}\label{eq:constant-lower}
\begin{aligned}
\left[
\frac12\log q+a_k+\frac12\log\pi
-\frac12\psi\left(\frac{1+\nu}{2}\right)
\right]\times
\left[
b_k+\frac12\log\pi
-\frac12\psi\left(\frac{1+\nu}{2}\right)
\right]
=O_k(\log q).
\end{aligned}
\end{equation}

\begin{lemma}\label{lem:hadamard-identities}
Let
\[
F(z)=\Lambda\left(\frac12+z,\chi\right),
\]
and suppose that the order of vanishing of $F$ at $z=0$ is $2m$.
Then one may choose one representative $\alpha_j$ from each nonzero
pair $\{\alpha,-\alpha\}$, counted with multiplicity, such that, with $u_j=\frac1{\frac14-\alpha_j^2}$, we have
\begin{equation}\label{eq:Lambda-prime-paired}
\frac{\Lambda'}{\Lambda}(1,\chi)
=
4m+\sum_j u_j,
\end{equation}
and
\begin{equation}\label{eq:Lambda-zero-sum}
\frac{\Lambda'}{\Lambda}(1,\chi)
=
\frac12
\sum_\rho
\frac1{\rho(1-\rho)},
\end{equation}
where $\rho$ runs over all nontrivial zeros of $\Lambda(s,\chi)$,
counted with multiplicity. Moreover,
\begin{equation}\label{eq:Lambda-second-exact}
\frac{\Lambda''}{\Lambda}(1,\chi)
=
2\frac{\Lambda'}{\Lambda}(1,\chi)
+
\left(
\frac{\Lambda'}{\Lambda}(1,\chi)
\right)^2
-
16m
-
\sum_j u_j^2.
\end{equation}
The series occurring above are absolutely convergent, and for every
nontrivial zero $\rho$,
\begin{equation}\label{eq:zero-positive}
\Re\frac1{\rho(1-\rho)}>0.
\end{equation}
\end{lemma}

\begin{proof}
By the functional equation, $F$ is an even entire function of order
one. By the Hadamard factorization theorem,
\begin{equation}\label{eq:hadamard-general}
F(z)
=
e^{a+bz}z^{2m}
\prod_{\alpha\neq0}
\left(1-\frac z\alpha\right)e^{z/\alpha},
\end{equation}
where $\alpha$ runs over the nonzero zeros of $F$, counted with
multiplicity.

Since $F$ is of order one, the exponent of convergence of its zeros
is at most one. In particular,
\begin{equation}\label{eq:alpha-square-sum}
\sum_{\alpha\neq0}\frac1{|\alpha|^2}<\infty.
\end{equation}
By the functional equation, the nonzero zeros occur in pairs
$\{\alpha,-\alpha\}$. Pairing the corresponding factors in
\eqref{eq:hadamard-general}, we obtain
\[
\left(1-\frac z\alpha\right)e^{z/\alpha}
\left(1+\frac z\alpha\right)e^{-z/\alpha}
=
1-\frac{z^2}{\alpha^2}.
\]
By \eqref{eq:alpha-square-sum}, the paired product converges locally
uniformly. Since both $F(z)$ and
\[
z^{2m}\prod_j
\left(1-\frac{z^2}{\alpha_j^2}\right)
\]
are even, the remaining exponential factor must also be even, and
hence $b=0$. Therefore
\begin{equation}\label{eq:hadamard-paired}
\Lambda\left(\frac12+z,\chi\right)
=
Cz^{2m}
\prod_j
\left(1-\frac{z^2}{\alpha_j^2}\right),
\end{equation}
where one representative $\alpha_j$ is chosen from each nonzero pair
$\{\alpha,-\alpha\}$, counted with multiplicity.

We next justify logarithmic differentiation of
\eqref{eq:hadamard-paired}. On every compact subset avoiding the
zeros, for all sufficiently large $|\alpha_j|$ we have uniformly in
$z$
\[
\left|
\frac{2z}{z^2-\alpha_j^2}
\right|
\ll
\frac1{|\alpha_j|^2}.
\]
Hence \eqref{eq:alpha-square-sum} implies that the logarithmic
derivative series converges absolutely and locally uniformly.
Therefore
\begin{equation}\label{eq:hadamard-logder}
\frac{d}{dz}
\log\Lambda\left(\frac12+z,\chi\right)
=
\frac{2m}{z}
+
\sum_j
\frac{2z}{z^2-\alpha_j^2}.
\end{equation}

Since $L(1,\chi)\neq0$, $z=\frac12$ is not a zero of $F$. Evaluating
\eqref{eq:hadamard-logder} at $z=\frac12$, we obtain
\[
\frac{\Lambda'}{\Lambda}(1,\chi)
=
4m+\sum_j u_j,
\qquad
u_j=
\frac1{\frac14-\alpha_j^2},
\]
which proves \eqref{eq:Lambda-prime-paired}.

For sufficiently large $|\alpha_j|$,
\[
|u_j|
\ll
\frac1{|\alpha_j|^2},
\]
and therefore
\begin{equation}\label{eq:u-absolute}
\sum_j|u_j|<\infty.
\end{equation}
In particular, all regroupings of the series below are legitimate.

If
\[
\rho=\frac12+\alpha_j
\]
is the corresponding nontrivial zero of $\Lambda(s,\chi)$, then
\[
\frac14-\alpha_j^2=\rho(1-\rho),
\]
and hence
\[
u_j=\frac1{\rho(1-\rho)}.
\]
For each noncentral pair $\{\rho,1-\rho\}$, the two zeros contribute
the same quantity $1/\{\rho(1-\rho)\}$, while each central zero
$\rho=\frac12$ contributes $4$. Since the multiplicity of the central
zero is $2m$, \eqref{eq:Lambda-prime-paired} may therefore be written
as
\[
\frac{\Lambda'}{\Lambda}(1,\chi)
=
\frac12
\sum_\rho
\frac1{\rho(1-\rho)}.
\]
Moreover,
\[
\sum_\rho
\left|
\frac1{\rho(1-\rho)}
\right|
=
8m+2\sum_j|u_j|
<\infty,
\]
so the series in \eqref{eq:Lambda-zero-sum} is absolutely convergent.

Since $\rho$ is a nontrivial zero, writing
\[
\rho=\beta+i\gamma,
\qquad
0<\beta<1,
\]
we have
\[
\begin{aligned}
\Re\frac1{\rho(1-\rho)}
&=
\Re\left(
\frac1\rho+\frac1{1-\rho}
\right)
\\
&=
\frac{\beta}{\beta^2+\gamma^2}
+
\frac{1-\beta}{(1-\beta)^2+\gamma^2}
>0.
\end{aligned}
\]
This proves \eqref{eq:zero-positive}. Since $\chi$ is real, the zeros
are stable under complex conjugation. Together with the absolute
convergence of \eqref{eq:Lambda-zero-sum}, this also shows that the
sum in \eqref{eq:Lambda-zero-sum} is real. In particular,
\begin{equation}\label{eq:Lambda-prime-positive}
\frac{\Lambda'}{\Lambda}(1,\chi)>0.
\end{equation}

We now differentiate \eqref{eq:hadamard-logder} once more. Since
\[
\frac{d}{dz}
\frac{2z}{z^2-\alpha_j^2}
=
\frac{2}{z^2-\alpha_j^2}
-
\frac{4z^2}{(z^2-\alpha_j^2)^2},
\]
and, on compact subsets avoiding the zeros, the right-hand side is
\[
\ll\frac1{|\alpha_j|^2}
\]
uniformly for all sufficiently large $|\alpha_j|$, the differentiated
series also converges locally uniformly. Thus termwise
differentiation is legitimate. Evaluating at $z=\frac12$, we get
\[
\left(
\frac{\Lambda'}{\Lambda}
\right)'(1,\chi)
=
-8m
+
\sum_j
\left(
2u_j-u_j^2
\right).
\]
Using
\[
\frac{\Lambda''}{\Lambda}
=
\left(
\frac{\Lambda'}{\Lambda}
\right)'
+
\left(
\frac{\Lambda'}{\Lambda}
\right)^2
\]
together with \eqref{eq:Lambda-prime-paired}, we obtain
\[
\frac{\Lambda''}{\Lambda}(1,\chi)
=
2\frac{\Lambda'}{\Lambda}(1,\chi)
+
\left(
\frac{\Lambda'}{\Lambda}(1,\chi)
\right)^2
-
16m
-
\sum_j u_j^2.
\]
Finally, \eqref{eq:u-absolute} implies
\[
\sum_j|u_j|^2<\infty.
\]
This proves the lemma.
\end{proof}

\begin{lemma}\label{lem:Lambda-second-lower}
We have
\begin{equation}\label{eq:Lambda-second-lower}
\frac{\Lambda''}{\Lambda}(1,\chi)
\geq
2\frac{\Lambda'}{\Lambda}(1,\chi).
\end{equation}
\end{lemma}

\begin{proof}
By \eqref{eq:Lambda-second-exact}, it is enough to prove that
\begin{equation}\label{eq:square-positive}
\left(
\frac{\Lambda'}{\Lambda}(1,\chi)
\right)^2
-
16m
-
\sum_j u_j^2
\geq0.
\end{equation}

Let $\{r_i\}_{i\in I}$ be the real terms among the $u_j$. By
\eqref{eq:zero-positive}, $r_i>0$.

We next consider the nonreal terms. Since $\chi$ is real, the zeros
of $\Lambda(s,\chi)$ are stable under complex conjugation. If $u_j$
is nonreal, then $\overline{\alpha_j}\neq\pm\alpha_j$, and therefore
\[
\{\overline{\alpha_j},-\overline{\alpha_j}\}
\]
is a different pair of nonzero zeros. Since one representative is
chosen from each pair $\{\alpha,-\alpha\}$, there exists an index
$k\neq j$ such that $\alpha_k=\pm\overline{\alpha_j}$. It follows that
\[
u_k
=
\frac1{\frac14-\alpha_k^2}
=
\frac1{\frac14-\overline{\alpha_j}^{\,2}}
=
\overline{u_j}.
\]

Thus the nonreal terms occur in conjugate pairs. Write them as $w_\ell,\overline{w_\ell},
\ell\in J$, and put
\[
s_\ell
=
w_\ell+\overline{w_\ell}
=
2\Re w_\ell.
\]
By \eqref{eq:zero-positive}, $s_\ell>0$. By the absolute convergence in \eqref{eq:u-absolute},
\[
\frac{\Lambda'}{\Lambda}(1,\chi)
=
4m
+
\sum_{i\in I}r_i
+
\sum_{\ell\in J}s_\ell.
\]
Regard $4m$ as the sum of $m$ copies of $4$, and let
$\{x_\nu\}$ denote the collection
\begin{align*}
\{\underbrace{4,\ldots,4}_{m\ {\rm times}}\}
\cup
\{r_i:i\in I\}
\cup
\{s_\ell:\ell\in J\}.  
\end{align*}
Then
\[
x_\nu>0,
\qquad
\sum_\nu x_\nu<\infty,
\qquad
\frac{\Lambda'}{\Lambda}(1,\chi)
=
\sum_\nu x_\nu.
\]

Furthermore,
\[
16m+\sum_j u_j^2
=
16m
+
\sum_{i\in I}r_i^2
+
\sum_{\ell\in J}
\left(
w_\ell^2+\overline{w_\ell}^{\,2}
\right),
\]
whereas
\[
\sum_\nu x_\nu^2
=
16m
+
\sum_{i\in I}r_i^2
+
\sum_{\ell\in J}s_\ell^2.
\]
Hence
\begin{align*}
&
\left(
\frac{\Lambda'}{\Lambda}(1,\chi)
\right)^2
-
16m
-
\sum_j u_j^2
=
\left(\sum_\nu x_\nu\right)^2
-
\sum_\nu x_\nu^2
+
\sum_{\ell\in J}
\left[
s_\ell^2
-
w_\ell^2
-
\overline{w_\ell}^{\,2}
\right].
\end{align*}

Since $\sum_\nu x_\nu<\infty$, the square can be expanded absolutely:
\[
\left(\sum_\nu x_\nu\right)^2
-
\sum_\nu x_\nu^2
=
2\sum_{\mu<\nu}x_\mu x_\nu.
\]
Also,
\[
\begin{aligned}
s_\ell^2
-
w_\ell^2
-
\overline{w_\ell}^{\,2}
=
(w_\ell+\overline{w_\ell})^2
-
w_\ell^2
-
\overline{w_\ell}^{\,2}
=
2w_\ell\overline{w_\ell}
=
2|w_\ell|^2.
\end{aligned}
\]
Therefore
\begin{equation}\label{eq:square-positive-expanded}
\begin{aligned}
\left(
\frac{\Lambda'}{\Lambda}(1,\chi)
\right)^2
-
16m
-
\sum_j u_j^2
=
2\sum_{\mu<\nu}x_\mu x_\nu
+
2\sum_{\ell\in J}|w_\ell|^2
\geq0.
\end{aligned}
\end{equation}
This proves \eqref{eq:square-positive}, and
\eqref{eq:Lambda-second-lower} follows from
\eqref{eq:Lambda-second-exact}.
\end{proof}

\begin{lemma}\label{lem:Lambda-prime-logq}
We have
\begin{equation}\label{eq:Lambda-prime-logq}
\frac{\Lambda'}{\Lambda}(1,\chi)
\gg\log q.
\end{equation}
\end{lemma}

\begin{proof}
Let
\[
N_\chi(T)
=
\#\{\rho=\beta+i\gamma:\ 0<\beta<1,\ |\gamma|\leq T\},
\]
where the zeros are counted with multiplicity. The standard
zero-counting formula gives
\[
N_\chi(T)
=
\frac{T}{\pi}
\log\frac{qT}{2\pi e}
+
O(\log(q(T+2))),
\]
with an absolute implied constant. Thus there exists an absolute
constant $C>0$ such that
\[
N_\chi(T)
\geq
\frac{T}{\pi}
\log\frac{qT}{2\pi e}
-
C\log(q(T+2)).
\]
For fixed $T$, this gives
\[
N_\chi(T)
\geq
\left(\frac{T}{\pi}-C\right)\log q-C_T
\]
for some constant $C_T>0$.

Choose a sufficiently large fixed value of $T$ such that $\frac{T}{\pi}>C$.
Then, for all sufficiently large $q$,
\[
N_\chi(T)\gg\log q.
\]

For every zero $\rho=\beta+i\gamma$ with $|\gamma|\leq T$, we have
\[
\begin{aligned}
\Re\frac1{\rho(1-\rho)}
=
\frac{\beta}{\beta^2+\gamma^2}
+
\frac{1-\beta}{(1-\beta)^2+\gamma^2}
\geq
\frac{\beta}{1+T^2}
+
\frac{1-\beta}{1+T^2}
=
\frac1{1+T^2}.
\end{aligned}
\]
By Lemma~\ref{lem:hadamard-identities}, the sum in
\eqref{eq:Lambda-zero-sum} is absolutely convergent and real.
Moreover, every summand has positive real part. Hence
\[
\begin{aligned}
\frac{\Lambda'}{\Lambda}(1,\chi)
=
\frac12
\sum_\rho
\Re\frac1{\rho(1-\rho)}
\geq
\frac12
\sum_{\substack{\rho=\beta+i\gamma\\|\gamma|\leq T}}
\Re\frac1{\rho(1-\rho)}
\geq
\frac1{2(1+T^2)}
N_\chi(T)
\gg\log q.
\end{aligned}
\]
This proves \eqref{eq:Lambda-prime-logq}.
\end{proof}

\begin{lemma}\label{lem:final-product}
We have, effectively,
\begin{equation}\label{eq:final-product}
L(1,\chi)
\frac{\Lambda'}{\Lambda}(1,\chi)
\gg1.
\end{equation}
\end{lemma}

\begin{proof}
We use \cite[Theorem~11.4]{MV}. If $L(s,\chi)$ has no exceptional
zero, then (11.7) of that theorem, evaluated at $s=1$, gives
\[
L(1,\chi)\gg\frac1{\log q}.
\]
Together with Lemma~\ref{lem:Lambda-prime-logq}, this proves
\eqref{eq:final-product} in this case.

Suppose instead that $L(s,\chi)$ has an exceptional real zero
$\beta$. Then (11.10) of \cite[Theorem~11.4]{MV}, evaluated at
$s=1$, gives
\[
L(1,\chi)\gg1-\beta.
\]
By the functional equation, $1-\beta$ is also a zero. Their
contribution to \eqref{eq:Lambda-zero-sum} is
\[
\frac12
\left(
\frac1{\beta(1-\beta)}
+
\frac1{(1-\beta)\beta}
\right)
=
\frac1{\beta(1-\beta)}.
\]
All the remaining terms have nonnegative real part by
\eqref{eq:zero-positive}. Since the zero sum is real, we obtain
\[
\frac{\Lambda'}{\Lambda}(1,\chi)
\geq
\frac1{\beta(1-\beta)}
\geq
\frac1{1-\beta}.
\]
Therefore
\[
L(1,\chi)
\frac{\Lambda'}{\Lambda}(1,\chi)
\gg1,
\]
and \eqref{eq:final-product} also holds in the exceptional case.
\end{proof}

\begin{proof}[Proof of Proposition~\ref{prop:main-term-lower-bound}]
Combining
\eqref{eq:main-lower-identity},
\eqref{eq:coefficient-lower},
\eqref{eq:constant-lower},
and Lemma~\ref{lem:Lambda-second-lower}, there exists a constant $C_k>0$ such that
\begin{equation}\label{eq:main-lower-before-final}
\frac{\mathcal P_k(q,\chi)}
     {L(1,\chi)}
\geq
\left(
\frac12\log q-C_k
\right)
\frac{\Lambda'}{\Lambda}(1,\chi)
-
C_k\log q.
\end{equation}

By Lemma~\ref{lem:Lambda-prime-logq},
\begin{align*}
\frac{\Lambda'}{\Lambda}(1,\chi)
\gg\log q.
\end{align*}
Hence, for all sufficiently large $q$, the two error terms on the
right-hand side of \eqref{eq:main-lower-before-final} can be absorbed,
and we obtain
\begin{equation}\label{eq:main-ratio-lower}
\frac{\mathcal P_k(q,\chi)}
     {L(1,\chi)}
\gg_k
\frac{\Lambda'}{\Lambda}(1,\chi)\log q.
\end{equation}

Finally, Lemma~\ref{lem:final-product} gives
\[
L(1,\chi)
\frac{\Lambda'}{\Lambda}(1,\chi)
\gg1.
\]
Since $L(1,\chi)>0$, it follows from
\eqref{eq:main-ratio-lower} that
\[
\mathcal P_k(q,\chi)
\gg_k
L(1,\chi)
\frac{\Lambda'}{\Lambda}(1,\chi)
\log q
\gg_k\log q.
\]
All the constants involved are effective. This completes the proof.
\end{proof}

%\textbf{Remark:} The recently announced quasi-Riemann hypothesis \cite{OAI26}, asserting that Dirichlet $L$-functions have no zeros in the half-plane \(\operatorname{Re}s>7/8\), provides a simpler approach to Proposition \ref{prop:main-term-lower-bound}. Indeed, standard estimates based on this uniform zero-free region give

%\[
%\frac{L^{(j)}(1,\chi)}{L(1,\chi)}
%\ll (\log\log q)^j,\qquad j=1,2,
%\]

%and

%\[
%L(1,\chi)\gg\frac1{\log\log q}.
%\]

%%%Recalling that \(c_A(q)=\log q+O_k(1)\) and \(c_S(q)=\frac12\log q+O_k(1)\), we obtain

%%%\[
%%%P_k(q,\chi)
%%=
%%%\frac12 L(1,\chi)(\log q)^2
%\left(1+O_k\left(\frac{\log\log q}{\log q}\right)\right).
%\]

%In particular,

%\[
%P_k(q,\chi)\gg_k
%\frac{(\log q)^2}{\log\log q},
%\]

%which strengthens Proposition 1.5. We retain the original proof, which does not depend on this recent result.

\section{Proof of the arithmetic application}
\label{hilbert proof}

\begin{proof}[Proof of Corollary~\ref{cor:hilbert}]
We retain the notation of
Section~\ref{subsec:arithmetic-application}.
By Corollary~\ref{cor non-vanishing},
there exists a newform
$f\in \mathcal{B}_k(q,\chi)$ such that
\[
L\left(\frac12,\operatorname{Ad}^2 f\right)
L\left(\frac12,\operatorname{Sym}^2 f\right)
\neq 0.
\]
Let $\pi_f$ be the automorphic representation
associated with $f$, and let
$\Pi_f=\operatorname{BC}_{F_q/\mathbb Q}(\pi_f)$.
We verify that $\Pi_f$ has the required
properties.

First, we show that $\Pi_f$ is cuspidal.
Since $\chi$ is a nontrivial quadratic
character of prime conductor and
$\chi(-1)=1$, the self-twist criterion
\cite[Lemma 2.6]{LW2012} implies that
\[
\pi_f\not\simeq\pi_f\otimes\chi.
\]
It follows from the cuspidality criterion
for quadratic base change
\cite[Proposition 2.3.1(5)]{R2000}
that $\Pi_f$ is cuspidal.
Moreover, since $F_q/\mathbb Q$ is split
at infinity, the two archimedean components
of $\Pi_f$ are holomorphic discrete series
representations of weight $k$.

The central character of $\Pi_f$ is trivial, since
\[
\omega_{\Pi_f}
=\omega_{\pi_f}\circ N_{F_q/\mathbb Q}
=\chi\circ N_{F_q/\mathbb Q}
=1.
\]
Hence $\Pi_f$ defines a cuspidal
automorphic representation of
$\mathrm{PGL}_2(\mathbb A_{F_q})$.

Next, we prove that $\Pi_f$ has full level.
At every finite place of $F_q$ lying
above a prime $p\neq q$, the representation
$\Pi_f$ is unramified, since $\pi_{f,p}$
is unramified and local base change
preserves unramifiedness. It remains to consider the unique prime $\mathfrak q$ of $F_q$ above $q$. Let $\chi_{q,q}$ denote the local component
at $q$ of the quadratic Hecke character
associated with $\chi$.
Since $a(\pi_{f,q})=a(\chi_{q,q})=1$,
the local classification and conductor
formulas \cite[Table 1]{LW2012} give
\[
\pi_{f,q}\simeq
\pi(\mu,\mu^{-1}\chi_{q,q}),
\]
where $\mu$ is unramified and
$\pi(\cdot,\cdot)$ denotes normalized
principal series induction.

Since $q$ is ramified in $F_q$, the
completion $K=F_{q,\mathfrak{q}}=\mathbb{Q}_q(\sqrt q)$ is a ramified quadratic extension of
$\mathbb Q_q$. Let $N=N_{K/\mathbb Q_q}$ denote the
corresponding norm map.
Since $\chi$ is the quadratic Hecke
character associated with
$F_q/\mathbb Q$, its local component
$\chi_{q,q}$ is the quadratic character
associated with $K/\mathbb Q_q$.
By local class field theory, $N(K^\times)=\ker\chi_{q,q}$. Consequently, $\chi_{q,q}\circ N=1$. By the compatibility of local base change with the local Langlands correspondence,
we obtain
\[
\begin{aligned}
\Pi_{f,\mathfrak q}
\simeq
\pi\left(
\mu\circ N,
(\mu^{-1}\chi_{q,q})\circ N
\right)\simeq
\pi\left(
\mu\circ N,
\mu^{-1}\circ N
\right).
\end{aligned}
\]
Since $\mu$ is unramified, so are
$\mu\circ N$ and $\mu^{-1}\circ N$.
Therefore $\Pi_{f,\mathfrak q}$ is
unramified. We conclude that
$\Pi_f$ is unramified at every finite
place of $F_q$, and hence $\mathfrak f_{\Pi_f}=\mathcal O_{F_q}$.

Finally, we relate the adjoint
$L$-function of $\Pi_f$ to the
$L$-functions appearing in our mixed
moment. At the level of local Langlands
parameters, taking the adjoint
representation commutes with base change.
Furthermore,
\[
\operatorname{AI}_{F_q/\mathbb Q}
(\mathbf 1_{F_q})
\simeq\mathbf 1_{\mathbb Q}\boxplus\chi.
\]
Thus the base-change and
automorphic-induction identity
\cite[Proposition 2.3.1(3)]{R2000}
yields
\[
\begin{aligned}
L_{F_q}(s,\Pi_f;\operatorname{Ad})
&=L_{\mathbb Q}
\left(s,\operatorname{Ad}\pi_f
\times\operatorname{AI}_{F_q/\mathbb Q}
(\mathbf1_{F_q})\right)=L_{\mathbb Q}
\left(s,\operatorname{Ad}\pi_f
\times(\mathbf1_{\mathbb Q}\boxplus\chi)\right)\\
&=L_{\mathbb Q}(s,\operatorname{Ad}\pi_f)
L_{\mathbb Q}(s,\operatorname{Ad}\pi_f\otimes\chi)=L_{\mathbb Q}(s,\operatorname{Ad}^2 f)
L_{\mathbb Q}(s,\operatorname{Sym}^2 f).
\end{aligned}
\]
This identity includes the ramified
local Euler factors.

Consequently,
\[
\begin{aligned}
L_{F_q}\left(\frac12,\Pi_f;
\operatorname{Ad}\right)
=
L\left(\frac12,\Ad^2 f\right)
L\left(\frac12,\Sym^2 f\right)\neq 0.
\end{aligned}
\]
This completes the proof.
\end{proof}

\section*{Acknowledgements}
The author would like to thank Prof.\ Bingrong Huang for suggesting the problem and for his help and encouragement, and Prof.\ Ze\'ev Rudnick for a helpful discussion and valuable comments. The author thanks Yunjian Peng for helpful discussions.

\subsection*{Use of AI Tools}
The author used ChatGPT (OpenAI, GPT-6.2) as an auxiliary tool for locating relevant references and improving the presentation of the manuscript. The author reviewed the outputs for accuracy and takes full responsibility for the mathematical content of this paper, including all results and proofs.

\end{document}